\pdfoutput=1
\documentclass{amsart}
\usepackage{amsmath}
\usepackage{amssymb}
\usepackage{mathtools}
\usepackage{mathrsfs}
\usepackage{amsthm}
\usepackage{float}
\usepackage{booktabs}
\usepackage{array}
\usepackage{placeins}
\usepackage{graphicx}
\usepackage{tikz}
\usepackage{tikz-cd}
\usepackage{xcolor}
\usetikzlibrary{arrows}
\usetikzlibrary{shapes.arrows}
\usetikzlibrary{positioning}
\usetikzlibrary{arrows.meta}
\usepackage{enumerate}
\usepackage[numbers,comma,sort&compress]{natbib}
\usepackage[colorlinks=true,citecolor=blue]{hyperref}
\DeclarePairedDelimiter\floor{\lfloor}{\rfloor}
\DeclarePairedDelimiter{\ceil}{\lceil}{\rceil}
\newcommand{\Z}{\mathbb{Z}}
\newcommand{\hex}{\mathrm{hex}}
\newcommand{\Stri}{S_{\triangle}}
\newtheorem{theorem}{Theorem}[section]
\newtheorem{corollary}[theorem]{Corollary}
\newtheorem{lemma}[theorem]{Lemma}
\newtheorem{proposition}[theorem]{Proposition}
\newtheorem{obs}[theorem]{Observation}
\newtheorem{conjecture}[theorem]{Conjecture}
\newtheorem{question}[theorem]{Question}
\newtheorem{mainthm}{Theorem}
\theoremstyle{definition}
\newtheorem{definition}[theorem]{Definition}
\theoremstyle{remark}
\newtheorem{remark}[theorem]{Remark}

\makeatletter
\AtBeginDocument{%
  \dimen@\dimexpr 11\p@-\footnotesep\relax
  \advance\skip\footins\dimen@
  \edef\ta@fnrulekern{\the\dimen@}%
  \let\ta@footnoterule\footnoterule
  \def\footnoterule{\kern-\ta@fnrulekern\relax\ta@footnoterule}}
\makeatother

\begin{document}

\title[The Sophie Taeuber-Arp Problem]{The Sophie Taeuber-Arp Problem: Partitioning Hexagons into Non-Congruent Convex Polyiamonds}

\author{\'Erika Rold\'an}
\address{\'Erika Rold\'an, Section de math\'ematiques, Universit\'e de Gen\`eve;
Max Planck Institute for Mathematics in the Sciences, Leipzig; and
Department of Statistical Learning, ScaDS.AI, Leipzig University}
\email{erika.roldan@unige.ch, roldan@mis.mpg.de}

\keywords{Mondrian art puzzle, convex polyiamonds, triangular lattice, dissections into non-congruent
pieces, Pell equations, exhaustive search}

\subjclass[2020]{Primary 52C20; Secondary 00A08, 05B45, 05B50, 11D09, 52-08}

\date{December 8, 2026}

\begin{abstract}
The Mondrian art puzzle asks to cut a square into pairwise non-congruent
rectangles with integer sides whose areas are as close as possible. We
introduce the analogous problem on the triangular lattice, the \emph{Sophie
Taeuber-Arp problem}: cut the regular hexagon of side $n$, made of $6n^2$ unit
triangles, into at least two pairwise non-congruent convex polyiamonds (convex
unions of unit triangles) whose areas are as close as possible. A partition is
perfect when the difference between its largest and smallest piece areas, its
defect, is zero. Our main results rule out perfect partitions into two, three
or four pairwise non-congruent convex polyiamonds, for every $n$. Every
partition of the hexagon into three convex polyiamonds is made either by two
straight cuts or by three cuts meeting at $120^\circ$. Using this description
we show that, for $n \ge 2$, every partition into three pairwise non-congruent
convex polyiamonds has defect at least 3, and that one of defect exactly 3
exists if and only if the Pell equation $x^2 - 3n^2 = -2$ has a solution in
positive integers with $4 \mid x - n$; this happens for infinitely many $n$,
first at $n = 11$. With four pairwise non-congruent pieces, defect 2 is reached
whenever $x^2 - 10m^2 = 1$ has a solution in positive integers and $n = 2m$,
hence for infinitely many $n$, first at $n = 12$.
Two exhaustive searches, each run by independent programs, give the minimum
defect for every $n \le 12$ and find no perfect partition for $n \le 38$.
\end{abstract}

\maketitle

\section{Introduction}\label{sec:intro}

The Mondrian art puzzle asks how evenly a square of integer side can be
cut into pairwise non-congruent rectangles with integer sides. Such a
partition is \emph{perfect} when all its rectangles have the same area.
Behind the puzzle stand two further questions: does a perfect partition
exist, and if so how many pieces must it use? Existence is unknown; a perfect Mondrian partition, should
it exist, needs at least nine rectangles~\cite{dalfo2021decompositions}, and
none exists through side length~1000~\cite{garciacolin2024perfect}. We
introduce the analogue on the triangular lattice, where the square becomes a
regular hexagon and the rectangles become convex polygons made of unit
triangles, and we ask all three questions there: how evenly can the hexagon
be cut, can it be cut perfectly, and with how many pieces?

In 1915--1916, before or alongside Mondrian's and Malevich's earliest
geometric abstractions~\cite{moma1981press}, Sophie Taeuber-Arp (1889--1943) produced
\emph{Vertical-Horizontal Compositions}, grids of colored rectangles derived
from textile structure, a subject she taught at the Zurich Kunstgewerbeschule.
From 1916 she also composed with triangles and circles, as in her Dada
tapestry \emph{Composition à triangles, rectangles et parties
d'anneaux}~\cite{pompidou1916tapisserie} and the triptych
\emph{Vertical-Horizontal Composition with Reciprocal
Triangles}~\cite{kmb2021livingabstraction}.
Her placement in the applied arts long kept her from the canon, although
the Museum of Modern Art gave her a first retrospective in the United States
in 1981~\cite{lanchner1981taeuberarp}; the retrospective \emph{Living
Abstraction} was shown in Basel, London and New York in
2021--2022~\cite{moma2021livingabstraction}. We name the problem after her.

The \emph{lattice lines} are the lines through the vertices of the
triangular lattice in the directions $0^\circ$, $60^\circ$ and $120^\circ$;
they cut the plane into unit triangles. For an integer $n \ge 1$, the regular hexagon $\hex(n)$, whose
sides have length $n$ and lie on lattice lines, contains $6n^2$ unit
triangles. A \emph{convex polyiamond}\footnote{The word \emph{polyiamond} is
O'Beirne's~\cite{obeirne1961pentominoes}, after Golomb's
polyominoes~\cite{golomb1954checker}; OEIS A096004 says ``convex triangular
polyominoes'', and Mansour and Rastegar~\cite{mansour2021enumeration} use
``convex polyiamonds'' for a larger class (Section~\ref{sec:related}).} is a union of unit triangles that
is a convex polygon; its \emph{area} is the number of unit triangles it
contains. Two convex polyiamonds are \emph{congruent} if an
isometry of the plane maps one onto the other. A \emph{partition} of
$\hex(n)$ into convex polyiamonds is a finite set of convex polyiamonds, its
\emph{pieces}, with pairwise disjoint interiors and union $\hex(n)$; its
\emph{defect} is the difference between its largest and smallest piece
areas.

\begin{definition}\label{def:staeuber}
A partition of $\hex(n)$ into at least two pairwise non-congruent convex
polyiamonds is \emph{perfect} when its defect is zero, and the
\emph{Sophie Taeuber-Arp number} $\Stri(n)$ is the minimum defect of such a
partition.
\end{definition}

Whether a perfect partition exists is again open: if one exists, it has at
least five pieces (Corollary~\ref{cor:r5}), and a computer search finds none
for $n \le 38$ (Observation~\ref{prop:noperfect20}).

\begin{figure}[htbp]
\centering
\includegraphics{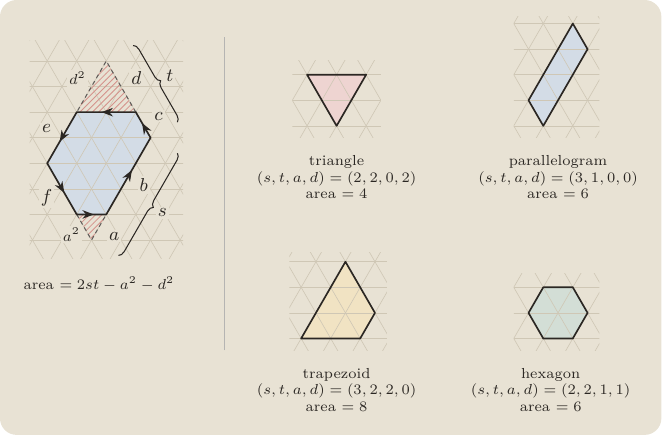}
\caption{A convex polyiamond is nothing more than an $s \times t$ parallelogram
with two corner triangles, of sides $a$ and $d$, shaved off; the area
$2st - a^2 - d^2$ counts the unit triangles that remain. Walked
counterclockwise, the sides of the shape on the left have the lengths
$a, b, c, d, e, f$ of Section~\ref{sec:count}, so that $s = a + b$ and
$t = c + d$. On the right are a triangle, a parallelogram, a trapezoid and a
regular hexagon, each with its parameters and its area.}
\label{fig:introshapes}
\end{figure}

On the square grid, the only convex grid-aligned shapes are rectangles,
given by two side lengths, with area their product. On the triangular
lattice a convex polyiamond is an $s \times t$ parallelogram with two corner
triangles, of sides $a$ and $d$, cut off (Figure~\ref{fig:introshapes}); it
is given by the four numbers $(s, t, a, d)$, and its area is
$2st - a^2 - d^2$.

A perfect partition into $r$ pieces needs $r$ non-congruent shapes of one
area. In the square case a prime area $p$ has a single rectangle,
$1 \times p$. On the triangular lattice every area other than 1, 2, 3 and 5 has at least
two convex polyiamonds (Proposition~\ref{prop:ck}). So a count of shapes,
which on the square grid excludes every prime area, excludes much less here.
For $n \ge 2$ it does not even rule out a perfect partition into two pieces:
among the shapes of area $3n^2$ are the half of $\hex(n)$ and a row of $3n^2$
unit triangles between two adjacent parallel lattice lines. The row is too long to
fit in $\hex(n)$, but a count does not see that. The obstructions of this
paper come from the geometry of the cuts and from arithmetic.

\subsection{Main results}\label{sec:mainresults}

The paper has three main theorems: the forms of a partition into three
pieces, the least defect of three pieces, and the absence of a perfect
partition into four pieces.

A partition problem begins with the question of what a partition can
look like. For two pieces the answer is short: every two-piece
partition of $\hex(n)$ is made by a single straight cut along a lattice line
(Lemma~\ref{lem:twopiece}),
and for $n \ge 2$ the optimal two-piece defect is $8n - 2$
(Corollary~\ref{prop:twopiece}). The first case with real geometry is
three pieces, and its answer is the structure theorem. In its statement, the
\emph{interface} of two pieces is their intersection, a \emph{chord} of a
convex region is its intersection with a lattice line that meets its
interior, and a \emph{lattice half-plane} is a closed half-plane bounded by a
lattice line.

\begin{mainthm}[structure]\label{thm:structure}
Every partition of $\hex(n)$ into three convex
polyiamonds has one of two forms:
\begin{enumerate}
\item[(i)] \emph{Two-chord partition}. One piece is $\hex(n) \cap H$ for a lattice half-plane $H$ (a chord
piece); a chord of the remaining convex region splits it into the other two
pieces.
\item[(ii)] \emph{Y-partition}. The three interfaces are segments meeting at a lattice
vertex $y$ in the interior of $\hex(n)$, pairwise at $120^\circ$, along rays with directions
$\{0^\circ, 120^\circ, 240^\circ\}$ or $\{60^\circ, 180^\circ, 300^\circ\}$; the pieces are the three $120^\circ$ wedges at
$y$ intersected with the hexagon.
\end{enumerate}
\end{mainthm}

\begin{figure}[b]
\centering
\includegraphics{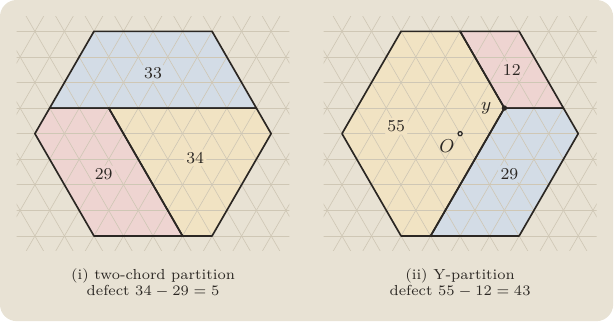}
\caption{The two forms of Theorem~\ref{thm:structure}, each shown by a
partition of $\hex(4)$ into three pairwise non-congruent convex
polyiamonds. Each piece is labeled with its area. In (i) a first cut
separates the piece of area 33 and a second cut splits the rest. In (ii)
three cuts meet at the lattice vertex $y$, pairwise at $120^\circ$; the
point $O$ is the center of the hexagon. Among the partitions of $\hex(4)$ into three pairwise non-congruent convex
polyiamonds, the one in (i) has the smallest defect
(Proposition~\ref{prop:families}), and the one in (ii) has the smallest
defect of its form (Proposition~\ref{prop:ybound}); both values are proved.}
\label{fig:structure}
\end{figure}

Figure~\ref{fig:structure} shows one partition of each form.
Theorem~\ref{thm:structure} is the lattice form of an
elementary fact: three convex sets that partition a convex region are cut out
by a convex 3-fan, that is, by three rays from a point, possibly outside the region, with
angles of at most $180^\circ$, or by two parallel lines (in the sense
of~\cite[Section~4.2]{roldanpensado2022survey}). On the lattice the cuts run
along lattice lines, and three cuts with no straight angle between them meet
at a lattice point at angles of $120^\circ$, which is what
Section~\ref{sec:ycase} uses. Theorems~\ref{thm:defect3} and~\ref{thm:four}
are new.

The structure theorem reduces the partitions into three pieces to $O(n^2)$
explicit configurations, and every three-piece result of the paper rests on
it, beginning with the question the puzzle asks: how close to perfect can
three pieces come? Write $D_r(n)$ for the minimum defect over all partitions of
$\hex(n)$ into exactly $r$ pairwise non-congruent convex polyiamonds,
with $D_r(n) = \infty$ when there is none, so that
$\Stri(n) = \min_{r \ge 2} D_r(n)$.

\begin{mainthm}[three pieces are never within two of perfect]\label{thm:defect3}
For every $n \ge 2$,
\[
D_3(n) \ \ge\ 3,
\]
with equality exactly when $x^2 - 3n^2 = -2$ has a solution in positive
integers with $4 \mid x - n$, that is, for $n = 11, 153, 2131, 29681, \dots$,
each term 14 times the previous one minus the one before.
\end{mainthm}

\begin{figure}[htbp]
\centering
\includegraphics{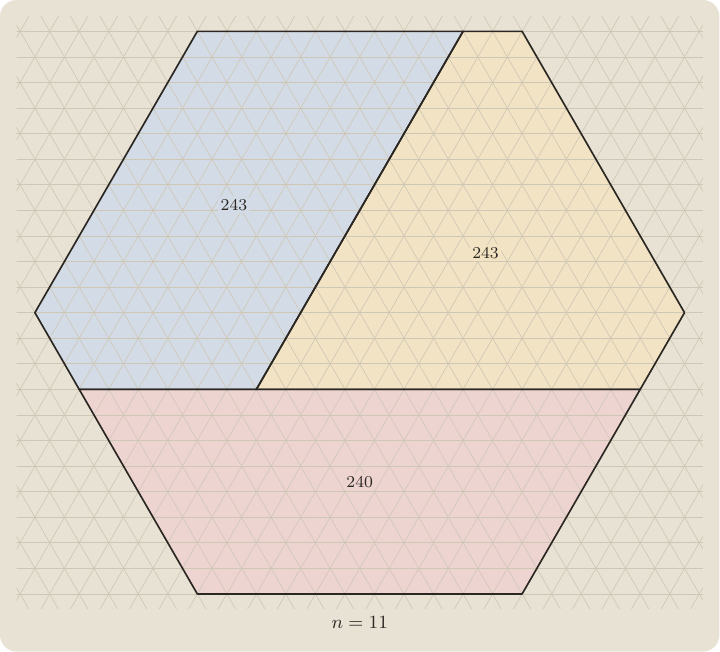}
\caption{The equality case $n = 11$ of Theorem~\ref{thm:defect3}: a
partition of $\hex(11)$ into three pairwise non-congruent convex
polyiamonds with defect 3. A first cut separates a trapezoid with
parallel sides 11 and 19, of area $19^2 - 11^2 = 240$, and a second cut
splits the rest into two pentagons of area 243, which are not congruent.
Three pieces of equal area would have area $2 \cdot 11^2 = 242$; the
trapezoid misses it by 2 because $19^2 - 3 \cdot 11^2 = -2$. No partition
of $\hex(11)$ into at least two pairwise non-congruent convex polyiamonds has
smaller defect (Observation~\ref{prop:upper}, by exhaustive search).}
\label{fig:defect3}
\end{figure}

For $n = 1$ the bound fails: $\hex(1)$ is cut into a triangle, a
parallelogram and a trapezoid, of areas 1, 2 and 3, with defect 2.
Figure~\ref{fig:defect3} shows the case $n = 11$.

Equality needs a chord piece of area $2n^2 - 2$, cut off by a chord of
length $x$ with $x^2 - 3n^2 = -2$, and a second cut that halves the rest;
Section~\ref{sec:pell} shows that such a cut exists exactly when
$4 \mid x - n$.

Two pieces (Lemma~\ref{lem:twopiece}) and three pieces
(Proposition~\ref{prop:noperfect3}) never make a perfect partition; the third
main theorem settles four pieces, for every $n$.

\begin{mainthm}[no perfect partition into four pieces]\label{thm:four}
For every $n \ge 1$, no partition of $\hex(n)$ into four pairwise
non-congruent convex polyiamonds has defect $0$.
\end{mainthm}

\begin{figure}[htbp]
\centering
\includegraphics{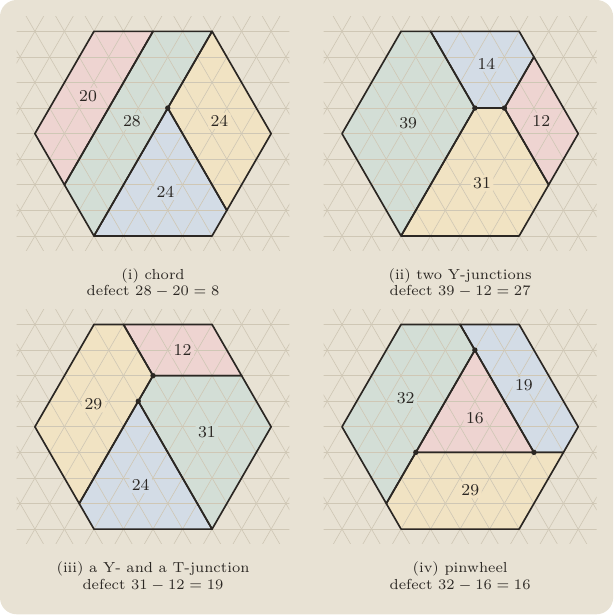}
\caption{The four forms of a partition of $\hex(n)$ into four convex
polyiamonds (Proposition~\ref{thm:fourforms}), each shown by a partition of
$\hex(4)$ into four pairwise non-congruent pieces, labeled with their
areas; each has the smallest defect among the partitions of $\hex(4)$ of its
form into four pairwise non-congruent pieces, in each case a computed value (Appendix~\ref{app:comp}). The
dots mark the interior vertices where three pieces meet: a \emph{Y-junction}
when the cuts meet there at $120^\circ$, a \emph{T-junction} when a cut ends
on another. In (i) the straight cut through the dot crosses the whole
hexagon, as does the cut on the left; (ii) has two Y-junctions; (iii) has a
Y-junction (the upper dot) and a T-junction (the lower one); in the
\emph{pinwheel} (iv) the three dots are T-junctions at the corners of the
triangle of area 16.}
\label{fig:fourforms}
\end{figure}

As for three pieces, the proof starts from the forms that a partition can
take. The proof of Theorem~\ref{thm:structure} counts angles at the points
where pieces meet; the same count shows that every partition of $\hex(n)$
into four convex polyiamonds has one of four forms
(Proposition~\ref{thm:fourforms}, Figure~\ref{fig:fourforms}). In each form,
four equal areas would either make $\sqrt6$ or $\sqrt{10}$ rational or force a
symmetry of the hexagon that maps one piece onto another. A Pell equation
appears again: when $x$ and $m$ are positive integers with $x^2 - 10m^2 = 1$,
the hexagon of side $n = 2m$ has a
partition into four pairwise non-congruent convex polyiamonds with defect 2
(Corollary~\ref{cor:defect2r4}), the first at $n = 12$. On the square grid a
Pell equation also gives bounded defect for infinitely many sides, with seven
rectangles and defect 280~\cite{okuhnslaughter2026bounded}; this refuted the
conjecture, open since the puzzle was posed, that the least defect there grows
with $n$.

\subsection{The road through the paper}\label{sec:road}

After the related work of Section~\ref{sec:related}, the paper follows the
number of pieces, from two to four, and then turns to the computer and to
what remains open.

\emph{Two pieces, and the shapes.} Section~\ref{sec:count} encodes a convex
polyiamond by its side tuple, settles the partitions into two pieces, and
shows that only the areas 1, 2, 3 and 5 have a single convex polyiamond.

\emph{Three pieces.} Section~\ref{sec:three} proves
Theorem~\ref{thm:structure}. Section~\ref{sec:ycase} treats the
Y-partitions: it gives the areas of their pieces and their defect in closed
form, with the sharp lower bounds $6n - 3$ when the three cuts do not meet at
the center of the hexagon and $12n - 5$ when the pieces are pairwise
non-congruent (Propositions~\ref{prop:distance} and~\ref{prop:ybound}), and
it shows that no partition into three pieces is perfect
(Proposition~\ref{prop:noperfect3}). Section~\ref{sec:d3} proves the
inequality of Theorem~\ref{thm:defect3}, with a lower bound on $D_3(n)$ for
every $n \ge 2$ (Corollary~\ref{cor:d3lower}), computes $D_3(n)$ for
$n \le 100$ (Observation~\ref{prop:d3values}), and shows that four pieces
reach defect 2 for infinitely many $n$ (Corollary~\ref{cor:defect2r4}).
Section~\ref{sec:pell} explains the value 3. It builds the partitions of
defect 3 by two cuts and shows that there are no others, which completes the
proof of Theorem~\ref{thm:defect3}. The same two cuts show exactly when the
lower bound of Section~\ref{sec:d3} is attained and give $D_3(n)$ on two more
infinite families, where it is 9 and 12 (Propositions~\ref{thm:pellfamily} and~\ref{cor:twocuts}), and a closed form for the best second cut
(Lemma~\ref{lem:bestcut}) gives $D_3(n)$ on the family $x^2 - 3n^2 = 1$ and
on the remaining members of the family $x^2 - 3n^2 = -2$
(Proposition~\ref{prop:families}).

\emph{Four pieces.} Section~\ref{sec:four} finds the four forms of a
partition into four pieces and proves Theorem~\ref{thm:four}.

\emph{Any number of pieces, by computer.} Sections~\ref{sec:perfect}
and~\ref{sec:upper} report two exhaustive searches, each run by independent
programs: there is no perfect partition for $n \le 38$
(Observation~\ref{prop:noperfect20}), and
$\Stri(n) = 2, 4, 3, 4, 3, 4, 4, 4, 5, 4, 3, 2$ for $n = 1, \dots, 12$
(Observation~\ref{prop:upper}). Appendix~\ref{app:comp} describes the
programs.

\emph{What remains.} Section~\ref{sec:open} asks whether a perfect partition
exists, as a challenge, and says why we think one more plausible here than
on the square grid; it also asks whether $\Stri(n)$ is bounded, which is open
for the square as well, and lists other open problems. On the square the least
defect is known to be $O(n^{5/6})$~\cite{garrison2026mondrian}; on the hexagon
even a bound $o(n)$ is open, since every bound we prove for all $n$ comes from
three pieces and is linear in $n$.

Of all this, the side tuples and the numbers of convex polyiamonds of each
area are known (Section~\ref{sec:count}), Theorem~\ref{thm:structure} is the
lattice form of an elementary fact, and the other results are new. None of
the proofs has been formalized in Lean yet, apart from the arithmetic of one
corollary; Section~\ref{sec:open} says what stands in the way, and ends with
an invitation.

\subsection{Related work}\label{sec:related}

The Mondrian art puzzle was posed by Gordon Hamilton on MathPickle in
2015~\cite{hamilton2015mondrian}. Ed Pegg Jr entered the optimal-defect sequence $M(n)$ into the OEIS as
A276523~\cite{oeisA276523}; its values, from Pegg, Gerbicz, Gaillard and M\"u{\ss}ig among others, are
known for every $3 \le n \le 66$ and for eleven more $n \le 85$, and for a fixed
number of rectangles the least defect is tabulated by Rodrigo and
Irvine~\cite{oeisA390265}. Garrison, Seiler, and
Semchankau~\cite{garrison2026mondrian} proved $M(n) \le 10\,n^{5/6}$ for all
large $n$, and O'Kuhn and Slaughter~\cite{okuhnslaughter2026bounded} cut squares of
infinitely many sides, the smallest of side 315, into seven pairwise
non-congruent rectangles with defect 280, so that $M(n) \le 280$ for infinitely
many $n$; their sides come from the Pell equation $p^2 - 19q^2 = -2$.
Lebowitz-Lockard and Tenenbaum~\cite{lebowitzlockard2026mondrian}
proved that the $n$ with $M(n) \ne 0$ have positive lower density. The
question with real sides is older: Brooks, Smith, Stone, and Tutte, writing
as Blanche Descartes, dissected a square into seven rectangles of equal area
and pairwise different shapes, and into any larger
number~\cite{descartes1971division, garciacolin2024perfect}. Dalf\'o, Fiol,
L\'opez, and Mart\'inez-P\'erez~\cite{dalfo2021decompositions} proved that seven
is the least number, and that seven or eight such rectangles need some
irrational sides, which gives the nine rectangles quoted above (their
Corollary~6.1). The search to
side 1000 is that of Garc\'ia-Col\'in, Leemans, M\"u{\ss}ig, and
Rold\'an~\cite{garciacolin2024perfect}. No convex region can be cut into finitely many, and at least two,
pairwise non-congruent equilateral triangles: Tutte proved it for the equilateral
triangle~\cite{tutte1948dissection}, and Buchman~\cite{buchman1981impossibility}
and Tuza~\cite{tuza1991dissections} for every convex region. Closest to our problem, Rodrigo computed the least defect of three and of
four distinct trapezoids with $60^\circ$ base angles that fill
$\hex(n)$~\cite{oeisA390738, oeisA390739}, and of three to five such trapezoids that fill an equilateral
triangle~\cite{oeisA390522, oeisA390523, oeisA391499};
his pieces are convex polyiamonds of one kind, so his two sequences for
$\hex(n)$ are restricted versions of $D_3(n)$ and $D_4(n)$ (at $n = 11$ his value for three pieces is
195, against $D_3(11) = 3$, and at $n = 12$ his value for four pieces is 72,
against the defect 2 of Corollary~\ref{cor:defect2r4}). We found no earlier work on partitions of a
lattice region into pairwise non-congruent convex polyiamonds in general, and
on December 8, 2026 neither the values of $D_3(n)$ nor those of $\Stri(n)$
matched a sequence of the OEIS; we have submitted them as A403340~\cite{oeisA403340} and
A403341~\cite{oeisA403341}.

The pieces we use have their own enumeration history. The number $c(k)$
of convex polyiamonds of area $k$ up to congruence is OEIS
A096004~\cite{oeisA096004}, contributed by Boddington in 2004 and extended
by Pfoertner and Rosenthal to $k = 5200$. Trump~\cite{trump2025convex} counts convex polyiamonds by
perimeter, with closed formulas for each of the five combinatorial types
(triangle, parallelogram, trapezoid, pentagon and hexagon), and gives
divisor formulas by area for some of the types. Mansour and Rastegar~\cite{mansour2021enumeration} derive generating
functions by perimeter for a larger class, the polyiamonds that are column-
and row-convex in two of the three lattice directions, whose number grows
exponentially with the perimeter, with growth constant 3. Extremal questions over polyiamonds have
their own line: the minimal-perimeter theorem of Harary and
Harborth~\cite{harary1976extremal}, which we use in
Section~\ref{sec:open}, and the maximal-holes results of Malen and
Rold\'an~\cite{malen2020extremalI, malen2020extremalII}.

Equal-area constraints alone can carry arithmetic obstructions:
Monsky~\cite{monsky1970dividing} proved that a square cannot be cut into an
odd number of triangles of equal area, a line continued
in~\cite{kasimatis1989dissections, kasimatisstein1990equidissections,
steinszabo1994algebra}. There the mechanism is a $2$-adic or $p$-adic
valuation; here perfection fails, for up to four pieces, by irrationality and by symmetry, and the
defect of three pieces is governed by a Pell equation. Tilings of the plane by
pairwise non-congruent triangles of equal area exist, even with bounded
perimeters~\cite{frettloh2016noncongruent}, but not with equal perimeters as well, which answers a question of
Nandakumar~\cite{kupavskii2018tilings}.

\section{Convex Polyiamonds and Partitions into Two Pieces}\label{sec:count}

This section encodes a convex polyiamond by the lengths of its sides,
settles the partitions of $\hex(n)$ into two pieces (Section~\ref{sec:two}),
and shows that only the areas 1, 2, 3 and 5 have a single convex polyiamond
up to congruence (Section~\ref{sec:counting}). The encoding and the counts
$c(k)$ are known~\cite{oeisA096004}. The
two-piece results are new, and the later sections use their lemmas on
interfaces and on chord areas. Proposition~\ref{prop:ck} is implied for
$k \ge 10$ by the bound $c(k) \ge \sqrt{k}/3$, which is stated without proof
in~\cite{oeisA096004} (Tian, 2020); we give a short proof of
Proposition~\ref{prop:ck}.

\subsection{Side tuples}\label{sec:tuples}

The lattice lines, the lines through lattice vertices in the
directions $0^\circ$, $60^\circ$ and $120^\circ$, cut the plane into the unit
triangles, which we also call \emph{cells}, so the interior of a unit triangle
meets no lattice line. Walked counterclockwise, the boundary of a convex polyiamond $P$ runs in each of the six
lattice directions at most once, in their cyclic order. We encode $P$ by the tuple $(a, b, c, d, e, f)$ of non-negative integers giving its side lengths
in the directions $0^\circ, 60^\circ, 120^\circ, 180^\circ, 240^\circ, 300^\circ$.
The boundary closes up, so $a + b = d + e$ and $b + c = e + f$; we put
$s = a + b$ and $t = c + d$. The shape is then determined by the four
parameters $(s, t, a, d)$, with $s, t \ge 1$ and $0 \le a, d \le \min(s, t)$,
and its other sides are $b = s - a$, $c = t - d$, $e = s - d$, $f = t - a$. It
is an $s \times t$ parallelogram, of $2st$ unit triangles, with two corner
triangles of sides $a$ and $d$ cut off (Figure~\ref{fig:introshapes}), so its
\emph{area} $|P|$, the number of its unit triangles, is
\[
2st - a^2 - d^2.
\]
Conversely every such quadruple other than $a = d = s = t$, of area 0, is the
tuple of a convex polyiamond; we call these quadruples and their tuples
\emph{valid}. The dihedral group $D_6$ acts on side tuples: the rotation by $60^\circ$
clockwise maps
$(a,b,c,d,e,f)$ to $(b,c,d,e,f,a)$, and a reflection maps it to
$(a,f,e,d,c,b)$. On the boundary walk these are a rotation and a reflection
of the shape. So two convex polyiamonds are congruent if and only if their
side tuples lie in one $D_6$-orbit. Indeed, an isometry of the plane that
carries one convex polyiamond onto another maps a corner and its two sides
to a corner and its two sides, hence lattice vertices and directions to
lattice vertices and directions; so it is a symmetry of the lattice.
When we name a shape by its tuple, we take the smallest tuple of its orbit in
lexicographic order, that is, the smallest cyclic shift of the tuple or of
its reversal.

For instance, the polyiamond on the left of Figure~\ref{fig:introshapes},
read counterclockwise from its lowest side, has the tuple
$(1, 3, 1, 2, 2, 2)$, so $s = 4$, $t = 3$ and its area is
$24 - 1 - 4 = 19$; its name is $(1, 2, 2, 2, 1, 3)$.
This parametrization is classical: an equivalent corner-cut description
appears in~\cite{oeisA096004} (Boddington, 2004) and is described as long
known in~\cite[\S1.1]{trump2025convex}.

\subsection{Warm-up: two pieces}\label{sec:two}

Two pieces show, in the simplest case, the three steps of the three-piece
theory of Sections~\ref{sec:three}--\ref{sec:pell}: the form of the cuts,
then the areas, then the optimum. Lemmas~\ref{lem:flat} and~\ref{lem:chord},
and the argument of Lemma~\ref{lem:twopiece}, serve again for three and for
four pieces.

A chord $\ell \cap \hex(n)$ of $\hex(n)$ is \emph{central} when the lattice line
$\ell$ passes through the center of the hexagon.

\begin{lemma}[interfaces are flat]\label{lem:flat}
In any partition of a convex region into convex polyiamonds, the interface
$P_i \cap P_j$ of two pieces is empty, a lattice vertex or a segment on a
lattice line.
\end{lemma}

\begin{proof}
$P_i \cap P_j$ is an intersection of two convex polygons, hence compact and convex. It has
empty interior, since the pieces have disjoint interiors, and a compact convex plane set
with empty interior is empty, a point, or a segment. Each piece is a union of
unit triangles, and two unit triangles with disjoint interiors meet in a
lattice vertex, in a lattice edge or not at all; so $P_i \cap P_j$ is a union
of lattice vertices and lattice edges. If it is a point, it is a lattice
vertex; if it is a segment, it is a union of collinear lattice edges, so it
lies on a lattice line.
\end{proof}

\begin{lemma}[chord areas]\label{lem:chord}
The lattice lines parallel to two opposite sides of $\hex(n)$ cut it into
$2n$ strips. A chord with $m \le n$ strips on one side cuts off the
trapezoid $(0, m, n, m, 0, n+m)$, of area
\[
C(m) = 2m(n+m) - m^2 = (m+n)^2 - n^2,
\]
and leaves $6n^2 - C(m)$. A non-central chord at offset $h \in [1, n-1]$
from the central one has $m = n - h$ strips on one side, and its pieces have
areas $3n^2 \mp h(4n-h)$, so their difference is
\[
\Delta(h) = 2h(4n-h).
\]
\end{lemma}

\begin{proof}
The trapezoid has $s = m$, $t = n + m$, $a = 0$ and $d = m$; the area formula
gives $C(m)$, and $C(n-h) = (n-h)(3n-h) = 3n^2 - h(4n-h)$. Its longer
parallel side is the chord, of length $n + m$, and the trapezoid is a
triangle of side $n + m$ with a triangle of side $n$ removed, which is the
second form of $C(m)$.
\end{proof}

\begin{lemma}[two-piece partitions are chord cuts]\label{lem:twopiece}
Every partition of $\hex(n)$ into two convex polyiamonds is cut by a chord,
so there are exactly $3(2n-1)$ of them. The two pieces are congruent when
the chord is central, and otherwise the defect is $\Delta(h)$, for the offset
$h$ of the chord; in particular $\hex(1)$ has no partition into two
non-congruent convex polyiamonds.
\end{lemma}

\begin{proof}
Let $\hex(n) = P_1 \cup P_2$. The interiors of $P_1$ and $P_2$ are disjoint
convex sets, so a line $\ell$ separates
them~\cite[Theorem~11.3]{rockafellar1970convex}: they lie in the two closed
half-planes $H_1$ and $H_2$ of $\ell$, and so do $P_1$ and $P_2$, which are the
closures of their interiors. If $\ell$ missed the interior of $\hex(n)$, one
piece would lie in $\ell$ and have empty interior; so $\ell$ meets it. A point
of $\hex(n)$ off $\ell$ lies in the piece on its side, since the other piece
lies in the other closed half-plane. The pieces are closed, so
$P_i = \hex(n) \cap H_i$, and the interface is the segment
$\ell \cap \hex(n)$, of positive length; by Lemma~\ref{lem:flat} it lies on a
lattice line, which is $\ell$. Conversely each of the $3(2n-1)$ chords,
$2n - 1$ in each direction, cuts $\hex(n)$ into two convex polyiamonds. A
central chord is a long diagonal, and the reflection across it, a lattice
symmetry, exchanges the two pieces. For $h \ge 1$ the areas differ, and the
defect is $\Delta(h)$ by Lemma~\ref{lem:chord}.
\end{proof}

\begin{corollary}[the optimal two-piece defect]\label{prop:twopiece}
For every $n \ge 2$,
\[
D_2(n) = \Delta(1) = 8n - 2,
\]
attained exactly by the six cuts at offset 1 (three directions, two sides),
since $\Delta(h) = 2h(4n-h)$ increases for $h \le 2n$.
\end{corollary}

The first cut of Figure~\ref{fig:structure}(i) is optimal for $n = 4$: at
offset $h = 1$ from the central line, it cuts off the trapezoid
$(0,3,4,3,0,7)$ of area 33 and leaves the hexagon $(1,4,4,4,1,7)$ of area 63,
with defect $\Delta(1) = 30$.

\subsection{Counting convex polyiamonds}\label{sec:counting}

By the congruence criterion of Section~\ref{sec:tuples}, the convex
polyiamonds up to congruence are the $D_6$-orbits of valid tuples.

\begin{definition}\label{def:ck}
For $k \ge 1$, $c(k)$ is the number of convex polyiamonds of area $k$ up to
congruence, that is, of $D_6$-orbits of side tuples of area $k$.
\end{definition}

This is sequence A096004~\cite{oeisA096004}.

\begin{proposition}\label{prop:ck}
$c(k) = 1$ for $k \in \{1, 2, 3, 5\}$, and $c(k) \ge 2$ for every other $k \ge 1$.
\end{proposition}

\begin{proof}
A valid quadruple has area at least $\max(s, t)$: if $s < t$, then
$2st - a^2 - d^2 \ge 2s(t - s) \ge t$, as $t \ge s + 1$; if $s = t$, then
$(a, d) \ne (s, s)$ and $2s^2 - a^2 - d^2 \ge 2s - 1 \ge s$; and $s > t$ is the
same case with $s$ and $t$ exchanged. So the convex polyiamonds of area at most 5
have $s, t \le 5$, and listing these quadruples gives one orbit of each area 1, 2,
3 and 5, and two of area 4. For every other $k$, two valid quadruples of area $k$
give non-congruent shapes. For $k = 4$: the triangle $(2, 2, 0, 2)$ and the
parallelogram $(1, 2, 0, 0)$. For $k = 2m \ge 6$: the parallelogram
$(1, m, 0, 0)$, with sides 1 and $m$, and either the parallelogram
$(2, m/2, 0, 0)$, with sides 2 and $m/2$ ($m$ even), or the hexagon
$(2, (m+1)/2, 1, 1)$ ($m$ odd). For odd $k \ge 7$: the trapezoid
$(1, (k+1)/2, 1, 0)$, whose legs have length 1, and, as $k \equiv 5$, $1$ or
$3 \pmod 6$, the pentagon $(3, (k+1)/6, 1, 0)$, the pentagon or hexagon
$(3, (k+5)/6, 1, 2)$, or the triangle or trapezoid $(3, (k+9)/6, 3, 0)$,
with legs of length 3 when $k \ge 15$. Each quadruple is valid with area $k$, and the two shapes
of each pair differ in their number of sides or in their side lengths.
\end{proof} 

\section{Three Pieces: The Structure Theorem}\label{sec:three}

With two pieces the cut crosses the hexagon (Lemma~\ref{lem:twopiece}); with
three, a cut may end on another one. This section proves
Theorem~\ref{thm:structure}: a partition of $\hex(n)$ into three convex
polyiamonds is made either by two straight cuts, one after the other, or by
three cuts that radiate from one interior lattice vertex at $120^\circ$, like a
Y (Figure~\ref{fig:structure}). The proof counts the angles of the pieces at
the points where they meet; the count holds for any number of pieces, and
Section~\ref{sec:four} uses it again for four.

\subsection{The network of a partition}

Fix a partition of $\hex(n)$ into $r \ge 2$ convex polyiamonds. Its
\emph{network} $N$ is the union of the interfaces between the pieces, a
finite union of lattice segments and points (Lemma~\ref{lem:flat}). No
interior point of a piece lies in another piece, and a point of the
interior of $\hex(n)$ outside $N$ lies in the interior of the only piece that
contains it, since the pieces are closed. So the interiors of the pieces are
the connected components of the interior of $\hex(n)$ minus $N$.

A piece that contains a lattice vertex $v$ interior to $\hex(n)$ contains some
of the six unit triangles at $v$, consecutive ones since it is convex: its
angle at $v$ is $60^\circ$, $120^\circ$ or $180^\circ$, unless it contains all six
(four or five of them would make an angle of $240^\circ$ or $300^\circ$,
impossible in a convex polygon).
We call $v$ a \emph{junction} of the network, of \emph{degree} $k$, when
$k \ge 3$ pieces contain it. Each piece occurs only once around $v$, so $v$ is
an end of $k$ segments of $N$, one between any two consecutive pieces, and
$k \le r$.

A junction of degree three is a \emph{Y-junction}, with angles
$(120^\circ, 120^\circ, 120^\circ)$, or a \emph{T-junction}, with angles
$(180^\circ, 120^\circ, 60^\circ)$; the two segments of a T-junction that bound
its angle of $180^\circ$ are opposite. Figure~\ref{fig:structure} shows a
T-junction in (i), where the second cut ends on the first, and a Y-junction
in (ii). A point of $N$ interior to
$\hex(n)$ that is not a junction lies in exactly two pieces, each with an
angle of $180^\circ$ there: inside a lattice edge only two unit triangles meet,
and at a lattice vertex two convex pieces take three triangles each.

If $k$
pieces contain a point of the boundary of $\hex(n)$, then $k - 1$ segments of
$N$ end at that point; we write $\nu$ for the number of these ends on the
whole boundary. In Figure~\ref{fig:structure}(i), for instance, $\nu = 3$:
the first chord has two ends on the boundary and the second cut has one. No
segment of $N$ runs along the boundary, where every lattice edge belongs to a
single unit triangle.

Each end of a maximal segment contained in $N$ lies on the boundary of
$\hex(n)$ or is a junction. Indeed, let $z$ be an end, interior to $\hex(n)$,
of a maximal segment $I \subseteq N$ on a line $\ell$. If $z$ were not a junction, exactly two pieces would contain
$z$, each with an angle of $180^\circ$ there, so on a small disk $D$ around $z$
their interface would be a diameter of $D$. It contains $I \cap D$, so it lies
on $\ell$ and extends $I$ beyond $z$, against the maximality of $I$.

So $N$ is a plane graph whose nodes are the junctions and the ends on the
boundary. Its \emph{edges} are the segments of $N$ between consecutive
nodes, so a junction of degree $k$ is an end of $k$ edges. An edge joins two
junctions, at most one edge for each pair, or a junction and the boundary,
or two points of the boundary, and then it is a chord.

\begin{lemma}[angle count]\label{lem:anglecount}
For every partition of $\hex(n)$ into $r \ge 2$ convex polyiamonds,
\[
\nu + \sum_v (\deg v - 2) = 2r - 2,
\]
where the sum runs over the junctions; and $\nu \ge 3$ when $r \ge 3$.
\end{lemma}

For the partition of Figure~\ref{fig:structure}(i) the identity reads
$3 + 1 = 2 \cdot 3 - 2$, its T-junction adding 1.

\begin{proof}
Give a corner of angle $\theta$ of a piece the weight $3 - \theta/60^\circ$, the
turning of its boundary at that corner in units of $60^\circ$, as in the
discrete Gauss--Bonnet theorem. The turnings of a convex polygon add up to
$360^\circ$, so the corners of each piece weigh 6 in all, and the corners of
all the pieces $6r$. Every corner lies in $N$ or on the boundary of
$\hex(n)$. At such a point, contained in $k$ pieces, the weights add up (an
angle of $180^\circ$ weighing 0) to $3k$ minus the angle that the pieces fill
divided by $60^\circ$: to $3(k - 2)$ in the interior of $\hex(n)$, to $3(k - 1)$
on a side, and to $1 + 3(k - 1)$ at a corner of the hexagon. Summing, with
the six corners of $\hex(n)$ giving the term 6,
$6r = 6 + 3\nu + 3\sum_v (\deg v - 2)$.

For the bound, walk once around the boundary of $\hex(n)$, noting the piece
that contains each point outside $N$. This piece changes $\kappa \le \nu$ times, at
the ends of segments, and $\kappa \ne 1$, since the walk ends in the piece where
it started. If $\kappa = 0$, one piece contains the
boundary and hence, being convex, the whole hexagon. If $\kappa = 2$, the boundary consists of two arcs, each in one piece, with
common ends $p$ and $q$. If $p$ and $q$ lie on one side of $\hex(n)$, the arc
that is not part of that side contains all six corners of $\hex(n)$, so by
convexity its piece is the whole hexagon. Otherwise the line through $p$ and
$q$ cuts $\hex(n)$ into two convex polygons whose vertices lie on the two
arcs, so each polygon lies in the piece of its arc, and these two pieces
cover $\hex(n)$: $r = 2$. Hence $\nu \ge \kappa \ge 3$ when $r \ge 3$.
\end{proof}

\subsection{Proof of the structure theorem}
Lemma~\ref{lem:anglecount} now gives Theorem~\ref{thm:structure}.

\begin{proof}[Proof of Theorem~\ref{thm:structure}]
Let $V$ be the number of junctions. With three pieces, every junction has
degree three, and Lemma~\ref{lem:anglecount} gives $\nu + V = 4$ and
$\nu \ge 3$. If $\nu = 4$, there is no junction, so every edge
joins two points of the boundary and is a chord, and there are two chords,
since there are four ends. They do not cross, since a crossing point would
be a junction, but they may share an end on the boundary; that end lies in
three pieces and counts twice in $\nu$. The pieces are the three regions into
which the two chords cut $\hex(n)$: the side of one chord away from the other
is a chord piece, and the second chord splits the remaining convex region,
form (i). If $\nu = 3$, there is one junction $y$. Its three edges cannot end
at another junction, so they end on the boundary and use all three ends
there, and the network consists of these three edges. If $y$ is a
T-junction, its two opposite edges form a chord; the side of the chord
without the third edge is a chord piece, and the third edge splits the other
side, form (i). If $y$ is a Y-junction, its three edges are rays from $y$
pairwise at $120^\circ$, in one of the two classes of directions, and the pieces
are the three sectors at $y$ cut by the hexagon, form (ii).
\end{proof}

A two-chord partition, form (i), is a
\emph{T-partition} when its second cut ends on the first chord, at a
T-junction, and a \emph{full-chord partition} when both cuts are chords of
$\hex(n)$.

\section{Quantifying the Y-Case: Exact Wedge Areas}\label{sec:ycase}

This section computes the areas of the three pieces of a Y-partition and its
defect in closed form, with sharp lower bounds on the defect: $6n - 3$ when its
three cuts do not meet at the center of the hexagon, and $12n - 5$ when the
pieces are pairwise non-congruent. On the way
it shows that no partition into three pieces is perfect
(Proposition~\ref{prop:noperfect3}). Sections~\ref{sec:d3}
to~\ref{sec:four} work in its coordinates and with its formulas. We use three
redundant coordinates, one per family of lattice lines: the price is one
linear relation, and what it buys is that lattice lines become integer level
sets and wedges become pairs of coordinate inequalities.

\subsection{Cube coordinates}

\begin{figure}[htbp]
\centering
\includegraphics{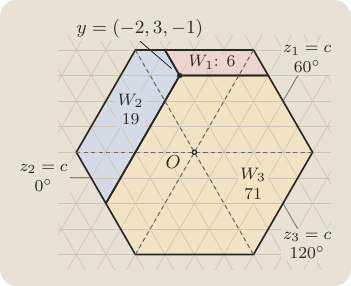}
\caption{Cube coordinates on $\hex(4)$: the lattice lines $z_1 = c$ (at
$60^\circ$), $z_2 = c$ (at $0^\circ$) and $z_3 = c$ (at $120^\circ$), the
center $O$ and the three mirrors $z_i = 0$ (dashed), and the class-A
Y-partition at the apex $y = (-2, 3, -1)$, whose pieces
$P_i = \hex(4) \cap W_i$, in the sectors of Lemma~\ref{lem:wedges}, have
areas 6, 19 and 71.}
\label{fig:coordinates}
\end{figure}

Fix the lattice basis $u = (1, 0)$,
$v = (1/2, \sqrt3/2)$, and let $O$, the hexagon center, be the origin. A point
$z_1 u + z_2 v$ has the coordinates $(z_1, z_2, z_3)$ with $z_3 = -z_1 - z_2$, so
that $z_1 + z_2 + z_3 = 0$.
The lattice lines are exactly the lines $z_1 = c$, $z_2 = c$ and $z_3 = c$ for
$c \in \Z$: the lines $z_2 = c$ have direction $0^\circ$, the lines $z_1 = c$
direction $60^\circ$, and the lines $z_3 = c$ direction $120^\circ$
(Figure~\ref{fig:coordinates}). We call
the three lines $z_i = 0$ through $O$ the \emph{mirrors}. Lattice vertices are
the points with $z \in \Z^3$, and
\[
\hex(n) = \{\, \max_i |z_i| \le n \,\},
\]
with side lines $z_i = \pm n$. We call the vertex $y$ where the three cuts of
a Y-partition meet its \emph{apex}, and write $y = (r_1, r_2, r_3) \in \Z^3$
with $r_1 + r_2 + r_3 = 0$; $y$ is interior iff
$\max_i |r_i| \le n - 1$. Put $\operatorname{dist}(y) \coloneqq \max_i |r_i|$, the lattice distance from $O$.
A Y-partition is of \emph{class A} if its three cuts have the directions
$0^\circ$, $120^\circ$ and $240^\circ$, and of \emph{class B} if they have the
directions $60^\circ$, $180^\circ$ and $300^\circ$; central inversion maps the
class-B Y-partition at $y$ onto the class-A one at $-y$.

\begin{lemma}[wedges are coordinate cones; no triangle is cut]\label{lem:wedges}
For the class-A Y-partition at apex $y$, the three wedges are
\[
W_1 = \{z_2 \ge r_2,\ z_3 \le r_3\}, \quad W_2 = \{z_3 \ge r_3,\ z_1 \le r_1\}, \quad W_3 = \{z_1 \ge r_1,\ z_2 \le r_2\},
\]
where $W_1$, $W_2$, $W_3$ are the sectors $[0^\circ, 120^\circ]$,
$[120^\circ, 240^\circ]$ and $[240^\circ, 360^\circ]$ at $y$, and the pieces are
$P_i = \hex(n) \cap W_i$; the pieces $P_1, P_2, P_3$ of the class-B Y-partition at $y$ are the
images under central inversion of the class-A pieces $P_1, P_2, P_3$ at $-y$, in that order. Every unit
triangle lies in exactly one wedge.
\end{lemma}

\begin{proof}
The sector $[0^\circ, 120^\circ]$ at $y$ is
$\{y + \lambda u + \mu(v - u) : \lambda, \mu \ge 0\}$; such a point has
$z = (r_1 + \lambda - \mu,\ r_2 + \mu,\ r_3 - \lambda)$, and
$(\lambda, \mu) \mapsto (z_2, z_3)$ is a bijection of the quadrant onto
$\{z_2 \ge r_2,\ z_3 \le r_3\}$. The other two wedges are its images under the
rotations by $120^\circ$ and $240^\circ$ about $y$, which shift the
coordinates cyclically. The wedge
boundary rays lie on lattice lines, and the interior of a unit triangle meets
no lattice line, so each triangle lies in exactly one wedge.
\end{proof}

The next proposition gives the piece areas in closed form as functions of the
apex, so that every later bound is a calculation: each piece is a
parallelogram with up to two corner triangles cut off, and $F$ below counts
its unit triangles.

\begin{proposition}[closed formulas]\label{prop:closed}
Define, for integers $x$, $\zeta$,
\[
F(x, \zeta) = 2(n-x)(n+\zeta) - x^2\,[x<0] - \zeta^2\,[\zeta>0],
\]
where $[P]$ is $1$ if $P$ holds and $0$ otherwise.
Then for every interior lattice apex $y = (r_1, r_2, r_3)$, the class-A piece
areas are
\[
f_1 = F(r_2, r_3), \qquad f_2 = F(r_3, r_1), \qquad f_3 = F(r_1, r_2), \qquad f_1 + f_2 + f_3 = 6n^2.
\]
The class-B areas at $y$ are the class-A areas at $-y$, in the same order.
\end{proposition}

\begin{proof}
The piece $P_1 = \hex(n) \cap W_1$ is the lattice parallelogram
$\{r_2 \le z_2 \le n,\ -n \le z_3 \le r_3\}$, of sides $n - r_2$ and $n + r_3$,
without its parts where $z_1 > n$ or $z_1 < -n$. These are the triangles at
its two corners of angle $60^\circ$, of sides $\max(-r_2, 0)$ and
$\max(r_3, 0)$, which fit in it: the first since $-r_2 \le n + r_3$, that is
$r_1 \le n$, and the second since $r_3 \le n - r_2$, that is $-r_1 \le n$. The
area formula of Section~\ref{sec:count} gives $f_1 = F(r_2, r_3)$, and a
cyclic shift of the coordinates gives $f_2$ and $f_3$. The wedges partition
$\hex(n)$ (Lemma~\ref{lem:wedges}), so the areas add up to $6n^2$. The
class-B areas follow by central inversion, a lattice symmetry of $\hex(n)$.
\end{proof}

\subsection{Lower bounds on the defect}

\begin{proposition}[the least defect at each distance from $O$]\label{prop:distance}
Let $n \ge 2$, and let $D(y)$ be the defect of the class-A Y-partition at $y$,
so that the class-B one at $y$ has defect $D(-y)$. For every interior lattice
apex $y \ne O$,
\[
D(y) \ \ge\ 3d(2n-d) \ \ge\ 6n-3, \qquad d = \operatorname{dist}(y) \in [1, n-1].
\]
Both inequalities are sharp: $3d(2n-d)$ is attained for each $d$, at
$y = (0, d, -d)$, and
$\min_{y \ne O} D(y) = 6n-3$, attained exactly at the three apexes one lattice step
from $O$ in the directions $60^\circ$, $180^\circ$, $300^\circ$ (class A; their negatives for class
B).
\end{proposition}

\begin{proof}
The rotation $\rho$ by $120^\circ$ and the reflection $\sigma$ across the
$0^\circ$ lattice line through $O$ act on apexes by
\[
\rho(r_1, r_2, r_3) = (r_3, r_1, r_2), \qquad \sigma(r_1, r_2, r_3) = (-r_3, -r_2, -r_1),
\]
and are
lattice symmetries of $\hex(n)$ preserving direction class A; they generate a
dihedral group $G$ of order 6 whose mirrors are the coordinate lines
$\{r_i = 0\}$. Each $g \in G$ maps the class-A Y-partition at $y$ onto the
class-A Y-partition at $g(y)$, so $D(g(y)) = D(y)$. Let
$T = \{r_1 \ge 0,\ r_2 \ge 0\}$, the closed sector of $60^\circ$ at $O$ between
the directions $0^\circ$ and $60^\circ$; a point of $T$ at distance $d \ge 1$
has $r_3 = -d$. With indices modulo $3$, among the six maps in $G$,
$\rho^{3-i}(y) = (r_{i+1}, r_{i+2}, r_i)$ has third entry $-d$ exactly when
$r_i = -d$, and $\rho^{i-1}\sigma(y) = (-r_{i+2}, -r_{i+1}, -r_i)$ has third
entry $-d$ exactly when $r_i = d$. In either case the first two entries have
sum $d$ and absolute values at most $d$, so they are non-negative and the image
lies in $T$. Since $r_1 + r_2 + r_3 = 0$ and $\max_j |r_j| = d$, at most one
entry is $-d$, at most one is $d$, and at least one occurs; both occur if and
only if the remaining entry is $0$, where the two maps give the same image
$(0, d, -d)$ or $(d, 0, -d)$. So $y$ has a unique image $(p, q, -d)$ in $T$,
with $p, q \ge 0$ and $d = p + q = \operatorname{dist}(y) \in [1, n-1]$; and if
$g(y) = (p, q, -d)$, then $\rho^2\sigma g(-y) = (q, p, -d)$, so class B follows
from class A at $-y$. On $T$, Proposition~\ref{prop:closed} gives
\begin{gather*}
f_1 = 2(n-q)(n-d), \qquad f_2 = 2(n+d)(n+p) - d^2 - p^2,\\
f_3 = 2(n-p)(n+q) - q^2.
\end{gather*}
With $d = p + q$, expanding gives
\[
f_3 - f_1 = q\,(6n - 4p - 3q), \qquad f_2 - f_3 = 2p\,(3n + q).
\]
Since $p, q \ge 0$ and $4p + 3q \le 4d < 6n$, both differences are
non-negative, so $f_1 \le f_3 \le f_2$ on $T$ and, with $q = d - p$,
\[
D(y) = f_2 - f_1 = 6nd - 3d^2 + 4dp - p^2 = 3d(2n-d) + p(4d-p).
\]
For $0 \le p \le d$ we have $p(4d - p) \ge 0$, with equality if and only if
$p = 0$, that is, at $(0, d, -d)$ and on its $G$-orbit; and
$3d(2n - d) - (6n - 3) = 3(d - 1)(2n - d - 1) \ge 0$ for $1 \le d \le n - 1$,
with equality if and only if $d = 1$. Both equalities hold if and only if
$(p, q, -d) = (0, 1, -1)$, whose $G$-orbit is the set of three apexes in the
statement; class B follows by inversion.
\end{proof}

The proof gives more than the bounds: if $(p, q, -d)$ is the image of $y$ in
$T$, the defect is exactly
\[
D(y) = 3d(2n-d) + p(4d-p),
\]
and the class-B Y-partition at $y$ has defect $3d(2n-d) + q(4d-q)$. For
exposition we state only the bounds; the proofs of
Proposition~\ref{prop:ybound} and Lemma~\ref{lem:equalwedges} use the exact
computation.

\begin{proposition}[no perfect three-piece partition]\label{prop:noperfect3}
For every $n \ge 1$, no partition of $\hex(n)$ into three pairwise
non-congruent convex polyiamonds has defect 0.
\end{proposition}

\begin{proof}
Suppose the three pieces each have area $2n^2$. By
Theorem~\ref{thm:structure} the partition has form (i) or form (ii). In form
(i), by Lemma~\ref{lem:chord} the side of the first chord with $m \le n$ strips has
area $C(m) = (m+n)^2 - n^2$ and the other side at least $3n^2 > 2n^2$; so the
chord piece is the side with $m$ strips, and $C(m) = 2n^2$. But
$(m+n)^2 = 3n^2$ is impossible, since $\sqrt3$ is irrational. In form (ii), let $y$ be the apex. If $y \ne O$, then
$n \ge 2$, and the defect is at least $6n - 3 > 0$
(Proposition~\ref{prop:distance}). At $y = O$ the rotation $\rho$ permutes the
three pieces, so they are congruent.
\end{proof}

Sadly for the defect problem, the cheapest apexes of
Proposition~\ref{prop:distance} lie on mirrors, and there two pieces are
congruent. We call a Y-partition \emph{admissible} when its pieces are
pairwise non-congruent.

\begin{lemma}[mirror apexes are inadmissible]\label{prop:mirror}
If $y \ne O$ lies on a
mirror $\{r_i = 0\}$, the Y-partition at $y$ (either class) has two congruent
pieces; at $y = O$ all three are congruent. Hence every admissible
Y-partition has $r_1 r_2 r_3 \ne 0$. For $n = 2$ no admissible
Y-partition exists.
\end{lemma}

\begin{proof}
Class A, $y$ on $\{r_2 = 0\}$: the reflection $\sigma$ of the proof of
Proposition~\ref{prop:distance} fixes $y$, preserves $\hex(n)$ and class A, and maps the sector
$[0^\circ, 120^\circ]$ at $y$ to $[240^\circ, 360^\circ]$, carrying $P_1$ onto $P_3$: congruent. Likewise
$\{r_1 = 0\}$ swaps $P_2, P_3$ and $\{r_3 = 0\}$ swaps $P_1, P_2$. At $y = O$ the rotation $\rho$
permutes the three pieces cyclically. Class B follows by inversion. For
$n = 2$ every interior $y \ne O$ is a lattice neighbor of $O$, and all six neighbors
lie on mirrors.
\end{proof}

\begin{proposition}[admissible Y-partitions: sharp bound $12n - 5$]\label{prop:ybound}
Let $n \ge 3$.
Every admissible Y-partition of $\hex(n)$ has defect $\ge 12n - 5$, and this is
sharp: the minimum is attained exactly at the six off-mirror apexes at
distance 2 (the orbit of $y = (1, 1, -2)$), in either class, with areas
\[
\{\,2n^2 - 6n + 4,\ \ 2n^2 - 3,\ \ 2n^2 + 6n - 1\,\}.
\]
\end{proposition}

\begin{proof}
By Lemma~\ref{prop:mirror}, an admissible apex $y$ has $r_1 r_2 r_3 \ne 0$, so
the image $(p, q, -d) \in T$ of $y$ (class A) or $-y$ (class B) has $p, q \ge 1$
and $2 \le d = p + q \le n - 1$. Both $p \mapsto p(4d - p)$ on $[1, d]$ and
$d \mapsto 3d(2n - d) + 4d - 1$ on $[2, n]$ increase strictly (derivatives
$4d - 2p > 0$ and $6(n - d) + 4 > 0$), so the exact defect after
Proposition~\ref{prop:distance} gives
$3d(2n - d) + p(4d - p) \ge 3d(2n - d) + 4d - 1 \ge 12n - 5$, with equality if
and only if $p = 1$ and $d = 2$. The $G$-orbit of $(1, 1, -2)$ consists of the
six off-mirror apexes at distance $2$ and is closed under $y \mapsto -y$; there
the formulas for $f_1, f_2, f_3$ in the proof of Proposition~\ref{prop:distance}
give the stated areas, distinct for $n \ge 3$, hence pairwise non-congruent
pieces.
\end{proof}

We record the converse of Lemma~\ref{prop:mirror}, which
Section~\ref{sec:four} needs.

\begin{lemma}[equal areas lie on mirrors]\label{lem:equalwedges}
Let $y \ne O$ be an interior lattice apex and $P_1, P_2, P_3$ the pieces of a
Y-partition at $y$ (Lemma~\ref{lem:wedges}). If
$\{i, j, k\} = \{1, 2, 3\}$, then $|P_i| = |P_j|$ if and only if $r_k = 0$, and
$P_i$ and $P_j$ are then congruent.
\end{lemma}

\begin{proof}
In the group $G$ of the proof of Proposition~\ref{prop:distance}, $\rho$ raises
the indices of the pieces and of the coordinates by one (modulo $3$) and
$\sigma$ exchanges the indices $1$ and $3$ of both, while central inversion
keeps them and negates $y$; so we may take class A with $y = (p, q, -d) \in T$.
By the factored differences on $T$ in that proof, $f_3 = f_1$ if and only if
$r_2 = q = 0$, $f_2 = f_3$ if and only if $r_1 = p = 0$, and $f_2 > f_1$, while
$r_3 = -d \ne 0$. Congruence when $r_k = 0$ is Lemma~\ref{prop:mirror}.
\end{proof}

\section{The Three-Piece Defect \texorpdfstring{$D_3(n)$}{D3(n)}}\label{sec:d3}

This section proves the inequality of Theorem~\ref{thm:defect3} and a lower
bound on $D_3(n)$ for every $n \ge 2$ (Corollary~\ref{cor:d3lower}), both free of
computation, and then computes $D_3(n)$ for $n \le 100$. Both proofs rest on
the areas of the chord pieces near the perfect share $2n^2$. In a partition
into three pieces, the \emph{deviation} of a piece is its area minus $2n^2$.

\begin{proposition}[chord pieces near the perfect share]\label{prop:pell}
Let $n \ge 2$. A chord piece of $m \le n - 1$ strips has area $2n^2 + e$, that
is deviation $e$, with $e = x^2 - 3n^2$ and $x = m + n \in (n, 2n)$ the length
of its chord; every chord piece of at least $n$ strips has deviation at least
$n^2$. A chord piece with $|e| \le 2$ exists if and only if
\begin{itemize}
\item $e = +1$: $x^2 - 3n^2 = 1$, that is $n \in \{4, 15, 56, 209, 780, \dots\}$, or
\item $e = -2$: $x^2 - 3n^2 = -2$, that is $n \in \{3, 11, 41, 153, 571, 2131, \dots\}$,
\end{itemize}
and in each family $n_{j+1} = 4n_j - n_{j-1}$.
\end{proposition}

\begin{proof}
By Lemma~\ref{lem:chord} a chord piece of $m \le n$ strips has area
$(m+n)^2 - n^2$, so $e = x^2 - 3n^2$, and $e = n^2$ at $m = n$; the other side
of a chord has area at least $3n^2$. The value $e = 0$ is impossible since
$\sqrt3$ is irrational, and $e = -1$ and $e = 2$ since a square is $0$ or $1$
modulo~3. The solutions of these two Pell equations are classical; we
recall the descent. If $(x, n)$ is a solution in positive integers of
$x^2 - 3n^2 = e$ with $|e| < 3n^2/4$, then $9n^2/4 < x^2 < 4n^2$, that is
$3n/2 < x < 2n$, so
$(x + n\sqrt3)(2 - \sqrt3) = (2x - 3n) + (2n - x)\sqrt3$ gives another
solution in positive integers, with $0 < 2n - x < n$. For $|e| \le 2$ we can
descend in this way while $n \ge 2$, since then $|e| < 3 \le 3n^2/4$, and we
stop at $n = 1$, where $x = 2$ for $e = 1$ and $x = 1$ for $e = -2$.
Multiplying back by $2 + \sqrt3$, of norm 1, we obtain all the solutions in
positive integers:
$x + n\sqrt3 = (2 + \sqrt3)^k$, $k \ge 1$, for $e = 1$, and
$x + n\sqrt3 = (1 + \sqrt3)(2 + \sqrt3)^k$, $k \ge 0$, for $e = -2$. This
gives the two lists and the recurrence, the condition $n \ge 2$ leaving out
the first solution of each family, with $n = 1$. Every solution with
$n \ge 2$ has $n < x < 2n$, since $n^2 < 3n^2 + e < 4n^2$, so $m = x - n$
strips give a chord piece of deviation $e$.
\end{proof}

We now prove the inequality of Theorem~\ref{thm:defect3}; its equality case is
proved in Section~\ref{sec:pell}, after Proposition~\ref{cor:twocuts}.

\begin{proof}[Proof of the inequality of Theorem~\ref{thm:defect3}]
Defect 0 is Proposition~\ref{prop:noperfect3}; defect 1 is impossible, since
three areas in $\{k, k+1\}$, not all equal, add up to $3k+1$ or $3k+2$, while
$3 \mid 6n^2$.
Suppose a three-piece partition has defect 2, with areas $2n^2 + e_i$. Ordered
as $e_1 \le e_2 \le e_3$, the deviations satisfy $e_3 = e_1 + 2$ and
$e_2 = -2e_1 - 2 \in [e_1, e_1 + 2]$; the two inequalities give
$-4/3 \le e_1 \le -2/3$, so $e_1 = -1$ and they are $-1, 0, +1$. Non-congruence plays no role in what follows; we exclude
these areas outright. By Theorem~\ref{thm:structure} the partition is a Y-partition or a two-chord
partition.

\emph{Y-case.} By Proposition~\ref{prop:distance}, any Y-partition with apex $y \ne O$ has defect $\ge 6n - 3 \ge 9 > 2$, and the central Y-partition has defect 0. So no Y-partition has defect 2.

\emph{Chord deviations.} By Proposition~\ref{prop:pell}, the only deviation of
a chord piece in $\{-1, 0, +1\}$ is $+1$, and it needs $x^2 - 3n^2 = 1$. So in
a two-chord partition of defect 2 the chord piece $P_0$ has deviation
$+1$, and the second cut must split the remainder into deviations $0$ and
$-1$. We show that it cannot.

\emph{Full-chord partitions.} The second chord is a chord of the remainder $R$.
If neither endpoint of its segment is an interior point of the first chord's
segment, then both its endpoints lie on the boundary of $\hex(n)$, so the segment is a full
chord of $\hex(n)$ and the piece of $R$ beyond it is a chord piece of $\hex(n)$.
Then two of the three deviations are chord deviations, and they are two
distinct members of $\{-1, 0, +1\}$; but the only chord deviation in that set is
$+1$, a contradiction.

\emph{T-partitions.} Otherwise the second chord ends at an interior point
of the first chord's segment, at a T-junction (Figures~\ref{fig:structure}(i)
and~\ref{fig:defect3} show partitions of this kind). After a lattice symmetry
of $\hex(n)$ we may take the first chord on the line $z_2 = \alpha$, with chord
piece $P_0 = \hex(n) \cap \{z_2 \ge \alpha\}$; deviation $+1$ means
$m = n - \alpha \le n - 1$ strips and $x := m + n = 2n - \alpha$, so
$\alpha = 2n - x \in [1, n-1]$. The reflection $z \mapsto (z_3, z_2, z_1)$,
which maps each line $z_2 = c$ to itself, lets us take the second chord on a
line $z_1 = w$. The T-junction $(w,\ \alpha,\ -\alpha-w)$ is interior, so
$|w| \le n - 1$ and $|\alpha + w| \le n - 1$. The two pieces of $R$ are
\[
P_1 = \hex(n) \cap \{z_1 \ge w,\ z_2 \le \alpha\}, \qquad P_2 = \hex(n) \cap \{z_1 \le w,\ z_2 \le \alpha\},
\]
and $P_1$ is the wedge $W_3$ at the T-junction, so $|P_1| = F(w, \alpha)$ by
Proposition~\ref{prop:closed}. Let $\delta = F(w, \alpha) - 2n^2$ be its
deviation; we must have $\delta \in \{0, -1\}$, and $P_2$ then carries the
other value. Put $\gamma := n + \alpha = 3n - x$, so $\gamma \ge n + 1 \ge 3$,
and let $e = x^2 - 3n^2$ be the deviation of $P_0$. If $w \ge 0$, the term
$w^2[w<0]$ of $F$ vanishes and $\alpha^2[\alpha>0] = \alpha^2$, so
$F(w, \alpha) = 2(n-w)\gamma - \alpha^2$, and with $\alpha = \gamma - n$ and
$x = 3n - \gamma$ this reads
\begin{equation}\label{eq:secondcut}
2\delta + e \ =\ \gamma\,(x - n - 4w) \qquad (w \ge 0). \tag{$\ast$}
\end{equation}
If $w < 0$, then $F(w, \alpha) = 2(n-w)\gamma - w^2 - \alpha^2$, and
\begin{equation}\label{eq:negw}
\delta \ =\ \alpha(2n-\alpha) + |w|(2n-|w|) + 2|w|\alpha \ \ge\ 4n \qquad (w < 0), \tag{$\ast\ast$}
\end{equation}
since $1 \le \alpha \le n - 1$ and $1 \le |w| \le n - 1$ make each of the
first two terms at least $2n - 1$ and the third at least 2. Neither identity
uses the value of $e$; both serve again in Section~\ref{sec:pell}. Here
$e = 1$: for $w \ge 0$ the left side of \eqref{eq:secondcut} is $\pm 1$,
which $\gamma \ge 3$ does not divide, and for $w < 0$, $\delta \ge 4n$. So no two-chord partition has defect 2, and $D_3(n) \ge 3$ for every $n \ge 2$.
\end{proof}

The chord deviations also bound $D_3(n)$ below for every $n \ge 2$, by how well
fractions $x/n$ approximate $\sqrt3$. For $n \ge 2$ set
\[
\delta_{\min}(n) \coloneqq \min_{n < x < 2n,\ x \in \Z} |x^2 - 3n^2|.
\]

\begin{corollary}\label{cor:d3lower}
For every $n \ge 2$,
\[
D_3(n) \ \ge\ \left\lceil \tfrac{3}{2}\,\delta_{\min}(n) \right\rceil.
\]
\end{corollary}

\begin{proof}
By Theorem~\ref{thm:structure} a three-piece partition is two-chord or Y.
Taking $x = \ceil{\sqrt3\, n}$, or $x = 3, 5$ for $n = 2, 3$, where
$\ceil{\sqrt3\, n} = 2n$, shows $\delta_{\min}(n) \le 2\sqrt3\, n + 1$. As
$\delta_{\min}(n)$ is an integer, the ceiling adds at most $1/2$, so
$\ceil{(3/2)\delta_{\min}(n)} \le 3\sqrt3\, n + 2 < 12n - 5$ for every
$n \ge 2$. An admissible Y-partition has defect at least $12n - 5$
(Proposition~\ref{prop:ybound}), and there is none for $n = 2$
(Lemma~\ref{prop:mirror}); so the Y-partitions satisfy the bound. In a
two-chord partition the chord piece has
$|e| \ge \min(\delta_{\min}(n), n^2) = \delta_{\min}(n)$ by
Proposition~\ref{prop:pell}, since $\delta_{\min}(n) < n^2$: $\delta_{\min}(2) = 3$,
$\delta_{\min}(3) = 2$, and $2\sqrt3\, n + 1 < n^2$ for $n \ge 4$.
Since the three deviations sum to 0, if one has absolute value $M$ then
another has the opposite sign with absolute value $\ge M/2$, so the defect is
at least $(3/2)M$ and, being an integer, at least $\ceil{(3/2)M}$.
\end{proof}

\begin{proposition}[two parallel chords]\label{prop:parallel}
Let $n \ge 4$ and $x = \floor{n\sqrt3}$. The two parallel chords on opposite
sides of the center that cut off $x - n$ and $x + 1 - n$ strips divide
$\hex(n)$ into two trapezoids of different areas and a hexagon, pairwise
non-congruent, of areas $x^2 - n^2$, $(x+1)^2 - n^2$ and
$8n^2 - x^2 - (x+1)^2$, with defect at most $4x - 1$. Hence
$D_3(n) < 4\sqrt3\,n$, and no Y-partition attains $D_3(n)$.
\end{proposition}

\begin{proof}
Since $n\sqrt3 < 2n - 1$ for $n \ge 4$, we have
$1 \le x - n < x + 1 - n \le n - 1$: each chord cuts off fewer than $n$
strips, from opposite sides, so the two do not meet, and they cut off the
trapezoids of Lemma~\ref{lem:chord}, of the two areas stated, which differ.
The middle piece contains the two corners of $\hex(n)$ that lie between the
chords, so it has six sides and is congruent to neither trapezoid. Put
$\xi = 3n^2 - x^2$ and $\eta = (x+1)^2 - 3n^2$; both are positive integers, as
$\sqrt3$ is irrational, and $\xi + \eta = 2x + 1$. The deviations of the three
pieces are $-\xi$, $\eta$ and $\xi - \eta$, so the defect is
$\max(\xi + \eta,\ 2\xi - \eta,\ 2\eta - \xi)$, which is at most $4x - 1$ because
$\min(\xi, \eta) \ge 1$ gives $\max(\xi, \eta) \le 2x$. Finally
$4x - 1 < 4\sqrt3\,n < 12n - 5$, and an admissible Y-partition has defect at
least $12n - 5$ (Proposition~\ref{prop:ybound}).
\end{proof}

So $\ceil{\tfrac32\,\delta_{\min}(n)} \le D_3(n) < 4\sqrt3\,n$ for
$n \ge 4$. The lower bound is 3 exactly when $\delta_{\min}(n) = 2$, that is
on the solutions of $x^2 - 3n^2 = -2$, infinitely many by
Proposition~\ref{prop:pell}, and Theorem~\ref{thm:defect3} says on which of them
$D_3(n) = 3$.

Corollary~\ref{cor:d3lower} also shows that $D_3(n)$ is small only on a sparse
set of $n$.

\begin{corollary}\label{cor:divergence}
$D_3(n) \to \infty$ along any sequence of $n \ge 2$ with
$\delta_{\min}(n) \to \infty$. For every $E$ there is a constant $C_E$ such
that the set $\{n : D_3(n) \le E\}$ has at most $C_E \log N$ members up to
$N \ge 2$; in particular it has density zero.
\end{corollary}

\begin{proof}
The first statement follows from Corollary~\ref{cor:d3lower}. For the
second, let $n \ge 2$: by Corollary~\ref{cor:d3lower}, $D_3(n) \le E$ implies
$x^2 - 3n^2 = e$ for some integer $x \in (n, 2n)$ and some $e$ with
$0 < |e| \le 2E/3$. As in the proof of Proposition~\ref{prop:pell}, every
solution in positive integers of $x^2 - 3n^2 = e$ comes
from one with $n^2 \le 4|e|/3$ by multiplications by $2 + \sqrt3$, each of
which more than doubles $n$, as $n$ becomes $x + 2n$. So each $e$ gives
$O(\log N)$ values $n \le N$.
\end{proof}

\begin{corollary}\label{cor:defect2r4}
For every $n \ge 2$, any partition of $\hex(n)$ into at least two pairwise
non-congruent convex polyiamonds with defect $\le 2$ has $r \ge 4$ pieces. The bound
is sharp for infinitely many $n$: if $x^2 - 10m^2 = 1$ in positive integers and
$n = 2m$, then $\hex(n)$ admits a partition into four pairwise non-congruent
convex polyiamonds with areas
$(\tfrac32 n^2 - 1,\ \tfrac32 n^2,\ \tfrac32 n^2,\ \tfrac32 n^2 + 1)$, defect 2,
and no partition of $\hex(n)$ into two, three or four pairwise non-congruent
convex polyiamonds has a smaller defect.
The first such $n$ are 12, 456 and 17316; at $n = 12$ the areas are
$(215, 216, 216, 217)$.
\end{corollary}

\begin{figure}[htbp]
\centering
\includegraphics{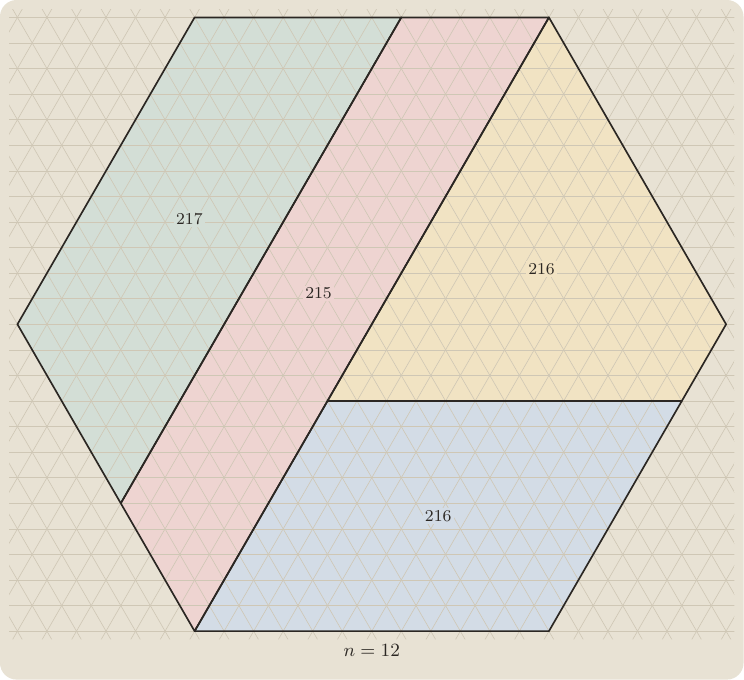}
\caption{The partition of $\hex(12)$ constructed in Corollary~\ref{cor:defect2r4}, optimal by Observation~\ref{prop:upper}: four pieces of areas 215,
216, 216 and 217, with defect $2 = \Stri(12)$, the smallest value of
$\Stri(n)$ for $2 \le n \le 12$.}
\label{fig:optimal12}
\end{figure}

\begin{proof}
$r = 2$ gives defect $\ge 8n - 2 \ge 14$ (Corollary~\ref{prop:twopiece}); $r = 3$ gives $\ge 3$
(Theorem~\ref{thm:defect3}).

Let $x^2 - 10m^2 = 1$ and $n = 2m$. If $m$ were odd, then
$x^2 = 10m^2 + 1 \equiv 3 \pmod 8$, which is not a square; so $m$ is even and
$4 \mid n$. Also $x^2 = \tfrac52 n^2 + 1$ gives $n < x < 2n$. The chords
$z_1 = x - 2n$ and $z_1 = 0$ and the cut $z_2 = -n/4$ of the side $z_1 \ge 0$
divide $\hex(n)$ into four pieces. The chord piece $\{z_1 \le x - 2n\}$ is the
trapezoid $(0,\, x-n,\, n,\, x-n,\, 0,\, x)$, of area
$C(x - n) = x^2 - n^2 = \tfrac32 n^2 + 1$, and $\{x - 2n \le z_1 \le 0\}$ is the
trapezoid $(0,\, 2n-x,\, x,\, 2n-x,\, 0,\, 2n)$, of area
$3n^2 - C(x - n) = \tfrac32 n^2 - 1$, as the side $z_1 \le 0$ is half the
hexagon. On the side $z_1 \ge 0$, $\{z_2 \le -n/4\}$ is the parallelogram
$(0,\, \tfrac34 n,\, n,\, 0,\, \tfrac34 n,\, n)$ of sides $n$ and $\tfrac34 n$,
of area $2 \cdot n \cdot \tfrac34 n = \tfrac32 n^2$, and $\{z_2 \ge -n/4\}$ is
the trapezoid $(0,\, n,\, \tfrac14 n,\, n,\, 0,\, \tfrac54 n)$, with the
remaining area $\tfrac32 n^2$. These two are not congruent, one being a
parallelogram and the other a trapezoid, and the other pairs differ in area.
The least solution of $x^2 - 10m^2 = 1$ in positive integers is $(19, 6)$,
and every solution comes from it by repeating
$(x, m) \mapsto (19x + 60m,\ 6x + 19m)$: for a solution with $m > 6$,
$(19x - 60m,\ 19m - 6x)$ is a solution in positive integers with a smaller
$m$. So there are infinitely many, and the first three give
$n = 12, 456, 17316$. At $n = 12$, $x = 19$:
the chords are $z_1 = -5$ and $z_1 = 0$, the cut is $z_2 = -3$, and the pieces
are $(0,7,12,7,0,19)$, $(0,5,19,5,0,24)$, $(0,9,12,0,9,12)$ and
$(0,12,3,12,0,15)$, of areas 217, 215, 216 and 216
(Figure~\ref{fig:optimal12}).

For the last statement, two or three pieces have defect at least 3 by the
first part. Four pieces do not have defect 0, by Theorem~\ref{thm:four}, whose
proof in Section~\ref{sec:four} does not use this corollary. And they do not
have defect 1: their areas would be $a$ or $a + 1$, not all equal, with a sum
$4a + j$, $1 \le j \le 3$, while the sum $6n^2$ is a multiple of 4 for even
$n$.
\end{proof}

\begin{figure}[htbp]
\centering
\includegraphics{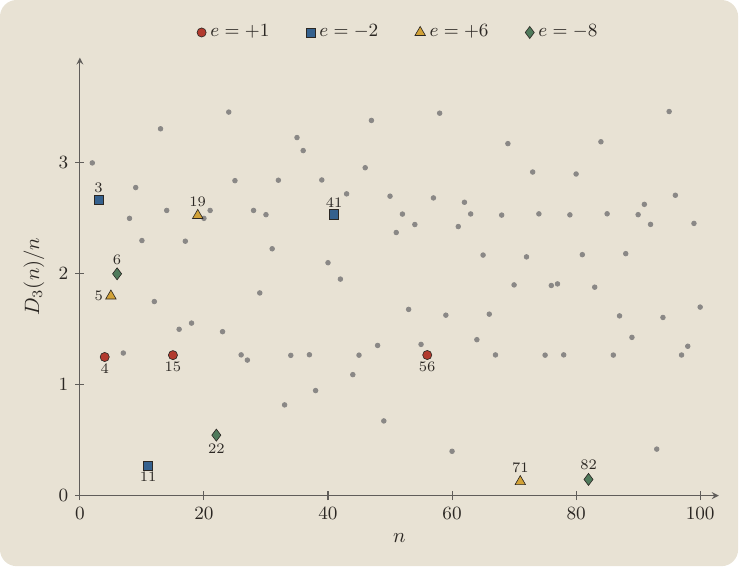}
\caption{$D_3(n)/n$ for $n = 2, \dots, 100$, the values of
Table~\ref{tab:d3} in the range of Theorem~\ref{thm:defect3}. The marked
points are the $n$ for which $x^2 - 3n^2 = e$ has a solution with
$n < x < 2n$, for $e = +1, -2, +6, -8$: then a chord piece of $\hex(n)$ has area
$2n^2 + e$ (Proposition~\ref{prop:pell}). Section~\ref{sec:pell} shows which of
the marked $n$ have small $D_3(n)$.}
\label{fig:d3plot}
\end{figure}

By Theorem~\ref{thm:structure}, $D_3(n)$ is a minimum over $O(n^2)$ two-chord
partitions and $O(n^2)$ Y-partitions, whose piece areas Lemma~\ref{lem:chord}
and Proposition~\ref{prop:closed} give in closed form (in a T-partition, one of the two other pieces is a wedge at the T-junction). A program that runs over them (Appendix~\ref{app:comp}) gives the following
values; Table~\ref{tab:d3} lists them and Figure~\ref{fig:d3plot} plots
$D_3(n)/n$.

\begin{obs}[exact values of $D_3(n)$]\label{prop:d3values}
Computed over the configurations of Theorem~\ref{thm:structure}
(Appendix~\ref{app:comp}), the values of $D_3(n)$ for $2 \le n \le 100$ are those of
Table~\ref{tab:d3}, and $D_3(153) = 3$, $D_3(209) = 265$, $D_3(306) = 12$, $D_3(571) = 1448$.
\end{obs}

These four values are also proved in Section~\ref{sec:pell}
(Propositions~\ref{cor:twocuts} and~\ref{prop:families}), like the bold
entries of Table~\ref{tab:d3} and those at $n = 3, 4, 15, 41, 56$.

\begin{table}[htbp]
\caption{The exact three-piece defect $D_3(n)$ for $1 \le n \le 100$. Each
row holds ten consecutive values of $n$, and the column gives the last
digit of $n$: the row $11$--$20$ starts with $D_3(11) = 3$ and ends with
$D_3(20) = 50$. The 26 values in bold are proved (Proposition~\ref{cor:twocuts}), as are those
at $n = 3, 4, 15, 41, 56$ (Proposition~\ref{prop:families});
the others are computed (Observation~\ref{prop:d3values}; $D_3(1) = 2$ by the census of
Appendix~\ref{app:comp}).}
\label{tab:d3}
\centering
\begin{tabular}{@{}l*{10}{r}@{}}
\toprule
 & \multicolumn{10}{c}{last digit of $n$} \\
\cmidrule(l){2-11}
$n$ & 1 & 2 & 3 & 4 & 5 & 6 & 7 & 8 & 9 & 0 \\
\midrule
1--10 & 2 & 6 & 8 & 5 & \textbf{9} & \textbf{12} & 9 & 20 & 25 & 23 \\
11--20 & \textbf{3} & 21 & 43 & 36 & 19 & \textbf{24} & \textbf{39} & 28 & 48 & 50 \\
21--30 & 54 & \textbf{12} & 34 & 83 & 71 & 33 & \textbf{33} & \textbf{72} & 53 & 76 \\
31--40 & 69 & 91 & \textbf{27} & 43 & 113 & 112 & 47 & \textbf{36} & 111 & 84 \\
41--50 & 104 & 82 & 117 & \textbf{48} & 57 & 136 & 159 & 65 & \textbf{33} & 135 \\
51--60 & 121 & 132 & 89 & \textbf{132} & \textbf{75} & 71 & 153 & 200 & 96 & \textbf{24} \\
61--70 & 148 & 164 & 160 & 90 & \textbf{141} & \textbf{108} & 85 & 172 & 219 & 133 \\
71--80 & \textbf{9} & 155 & 213 & 188 & 95 & \textbf{144} & \textbf{147} & 99 & 200 & 232 \\
81--90 & 176 & \textbf{12} & 156 & 268 & 216 & 109 & \textbf{141} & \textbf{192} & 127 & 228 \\
91--100 & 239 & 225 & \textbf{39} & 151 & 329 & 260 & 123 & \textbf{132} & \textbf{243} & 170 \\
\bottomrule
\end{tabular}
\end{table}

The computed values, for $2 \le n \le 300$ and $n = 306, 571$, show more
(Appendix~\ref{app:comp}). A T-partition attains $D_3(n)$ at every such $n$
except $n = 24$, $129$, $177$, $248$ and $282$, where only the two parallel chords
of Proposition~\ref{prop:parallel} do; at $n = 95$ both kinds attain it.
No Y-partition is optimal: for $n \ge 4$ by Proposition~\ref{prop:parallel},
for $n = 3$ since $D_3(3) = 8 < 12 \cdot 3 - 5$, and for $n \le 2$ none is
admissible (Lemma~\ref{prop:mirror}). At every computed $n$,
$D_3(n) \le 2\floor{n\sqrt3} + 1$, about half the bound of
Proposition~\ref{prop:parallel}, with equality exactly at $n = 24$, $95$, $129$,
$177$, $248$ and $282$; the largest ratio is
$D_3(129)/129 = 447/129 \approx 3.465$. Corollary~\ref{cor:d3lower}
is attained at 26 values of $n \le 100$, beginning with
$n = 5, 6, 11, 16, 17$, and at $n = 153$ and $n = 306$; Section~\ref{sec:pell}
proves these values (Proposition~\ref{cor:twocuts}).

\section{The Pell Mechanism and Exact Values of \texorpdfstring{$D_3(n)$}{D3(n)}}\label{sec:pell}

In Table~\ref{tab:d3}, $D_3(11) = 3$ lies between $D_3(10) = 23$ and
$D_3(12) = 21$. A three-piece partition of small defect needs a chord piece
of area $2n^2 + e$ with $e = x^2 - 3n^2$ small, a Pell condition on $n$
(Proposition~\ref{prop:pell}), and a second cut that halves the rest, which
the cut of Proposition~\ref{thm:pellfamily} does whenever $4 \mid x - n$.
When $e = -2$ this gives $D_3(n) = 3$, and the value 3 occurs nowhere else
(Theorem~\ref{thm:defect3}).

At $n = 11$ (Figure~\ref{fig:defect3}) the chord piece is the $e = -2$
member $x = 19$, of area $240$, and a second cut halves the rest, of area
486, into $243 + 243$. By \eqref{eq:secondcut}, a second cut on $z_1 = w$
with $w \ge 0$ halves the remainder, that is, gives $\delta = -e/2$, exactly
when $4w = x - n$; this is the cut $z_1 = (x - n)/4$ of
Proposition~\ref{thm:pellfamily}. Along the family $x^2 - 3n^2 = -2$,
$x + n\sqrt3$ is multiplied by $2 + \sqrt3$ from one member to the next, so
$x - n$ changes by $2n$, which is 2 modulo 4 since $n$ is odd (a square is $0$
or $1$ modulo $4$, so $x^2 = 3n^2 - 2$ forces $n$, and then $x$, to be odd): the
members
with $4 \mid x - n$ are alternate ones, beginning with $n = 11, 153, 2131$. At the
other members, $n = 3, 41, 571, \dots$, no second cut halves the rest, and
$D_3(n) = 2\gamma$ with $\gamma = 3n - x$
(Proposition~\ref{prop:families}): $D_3(3) = 8$, $D_3(41) = 104$ and
$D_3(571) = 1448$.

\begin{proposition}[two cuts]\label{thm:pellfamily}
Let $n$ and $x$ be integers with $n < x < 2n$ and $4 \mid x - n$ (so $n \ge 5$).
Put $\alpha = 2n - x$, $\beta = (x - n)/4$ and $e = x^2 - 3n^2$. In the cube
coordinates of Section~\ref{sec:ycase}, the three sets
\begin{gather*}
P_0 = \hex(n) \cap \{z_2 \ge \alpha\}, \\
P_1 = \hex(n) \cap \{z_2 \le \alpha,\ z_1 \ge \beta\}, \qquad
P_2 = \hex(n) \cap \{z_2 \le \alpha,\ z_1 \le \beta\}
\end{gather*}
form a partition of $\hex(n)$ into three pairwise non-congruent convex
polyiamonds, of areas $2n^2 + e$, $2n^2 - e/2$ and $2n^2 - e/2$; so
$D_3(n) \le \tfrac32 |e|$.
\end{proposition}

\begin{proof}
Figure~\ref{fig:defect3} shows the case $n = 11$, $x = 19$, turned by
$180^\circ$: the cut on
$z_2 = \alpha$ cuts off the trapezoid $P_0$, with parallel sides $n$ and $x$,
and the cut on $z_1 = \beta$ ends on it.
As $n < x < 2n$, $1 \le \alpha \le n - 1$; and $x - n$ is a positive multiple of
4, so $\beta \ge 1$. As $x \equiv n \pmod 2$, $e$ is even, and $e \ne 0$ since
$\sqrt3$ is irrational. Moreover
$n - \alpha - \beta = (x - n) - (x - n)/4 = 3\beta$.

The cuts lie on the lattice lines $z_2 = \alpha$ and $z_1 = \beta$, so each of
the three sets is the intersection of $\hex(n)$ with lattice half-planes,
hence a convex polyiamond, and every unit triangle of $\hex(n)$ lies in
exactly one of them, since the interior of a unit triangle meets no lattice
line.

The piece $P_0$ is the chord piece of $m = n - \alpha$ strips, of area
$(2n - \alpha)^2 - n^2 = x^2 - n^2 = 2n^2 + e$ (Lemma~\ref{lem:chord}). The
chord piece $\hex(n) \cap \{z_1 \ge \beta\}$, of $m = n - \beta$ strips, has
area $(2n - \beta)^2 - n^2$, and its part with $z_2 \ge \alpha$ is the lattice
triangle $\{z_1 \ge \beta,\ z_2 \ge \alpha,\ z_3 \ge -n\}$. Indeed, where
$z_1 \ge \beta > 0$ and $z_2 \ge \alpha > 0$, the condition $z_3 \ge -n$
implies the other constraints of $\hex(n)$. The triangle has the vertices
$(z_1, z_2) = (\beta, \alpha)$, $(n - \alpha, \alpha)$, $(\beta, n - \beta)$, so
its side is $n - \alpha - \beta = 3\beta$ and its area $9\beta^2$. Hence
\[
|P_1| = (2n - \beta)^2 - n^2 - 9\beta^2 = 3n^2 - 4n\beta - 8\beta^2.
\]
Since $x = n + 4\beta$, we have $e = 16\beta^2 + 8n\beta - 2n^2$, so
$|P_1| = 3n^2 - 4n\beta - 8\beta^2 = 2n^2 - e/2$, and
$|P_2| = 6n^2 - |P_0| - |P_1| = 2n^2 - e/2$.

The piece $P_0$ has a different area from the other two, as $e \ne 0$. In the coordinates
$(z_1, z_2)$, the piece $P_1$ has the vertices $(\beta, -n)$, $(n, -n)$, $(n, 0)$,
$(n - \alpha, \alpha)$, $(\beta, \alpha)$, and side lengths $n - \beta$, $n$,
$\alpha$, $3\beta$, $n + \alpha$; the piece $P_2$ has the vertices
$(\beta, \alpha)$, $(\beta, -n)$, $(0, -n)$, $(-n, 0)$, $(-n, \alpha)$, and side
lengths $n + \alpha$, $\beta$, $n$, $\alpha$, $n + \beta$. Since $\alpha, \beta \ge 1$, we
have $\alpha < n$ and $3\beta = n - \alpha - \beta \le n - 2$, so the piece $P_1$ has
one side longer than $n$ and $P_2$ has two, and they are not congruent. The
defect is $\tfrac32 |e|$.
\end{proof}

\begin{proposition}\label{cor:twocuts}
\begin{enumerate}
\item[(a)] For $n \ge 2$, $D_3(n) = \ceil{\tfrac32\,\delta_{\min}(n)}$ if and only if
$\delta_{\min}(n) = |x^2 - 3n^2|$ for an integer $x$ with $n < x < 2n$ and
$4 \mid x - n$; then $D_3(n) = \tfrac32\,\delta_{\min}(n)$. In particular the
bound of Corollary~\ref{cor:d3lower} is never attained when $\delta_{\min}(n)$
is odd.
\item[(b)] If $X^2 - 3N^2 = -2$ in positive integers with $N \ge 3$, then
$D_3(2N) = 12$; moreover $D_3(N) = 3$ when $4 \mid X - N$, and $D_3(X) = 9$
when $4 \nmid X - N$.
\end{enumerate}
\end{proposition}

\begin{proof}
(a) If there is such an $x$, Corollary~\ref{cor:d3lower} gives
$D_3(n) \ge \tfrac32\,\delta_{\min}(n)$, an integer since $x \equiv n \pmod 2$
makes $\delta_{\min}(n)$ even, and Proposition~\ref{thm:pellfamily} gives the
reverse inequality.

Conversely, take a partition into three pairwise non-congruent pieces of
defect $\ceil{\tfrac32\,\delta_{\min}(n)}$. It is not a Y-partition: there is
none for $n = 2$ (Lemma~\ref{prop:mirror}), and for $n \ge 3$ an admissible
one has defect at least $12n - 5$ (Proposition~\ref{prop:ybound}), more than
this bound (proof of Corollary~\ref{cor:d3lower}). So it is cut by two chords
(Theorem~\ref{thm:structure}). A piece whose deviation is $M$ in absolute
value makes the defect at least $\ceil{\tfrac32 M}$ (proof of
Corollary~\ref{cor:d3lower}), so no piece deviates by more than
$\delta_{\min}(n)$, while a chord piece has $|e| \ge \delta_{\min}(n)$, and as
$\delta_{\min}(n) < n^2$ it has at most $n - 1$ strips
(Proposition~\ref{prop:pell}). So every chord piece has deviation
$e = x^2 - 3n^2$ with $|e| = \delta_{\min}(n)$ and $n < x < 2n$. The other two
deviations add up to $-e$, and the defect is $\ceil{\tfrac32 |e|}$ only if
they are $-e/2$ and $-e/2$ when $e$ is even, and $-(e+1)/2$ and $-(e-1)/2$
when $e$ is odd. Neither is the deviation of a chord piece: in absolute value
they are smaller than $\delta_{\min}(n)$, except when $\delta_{\min}(n) = 1$;
then $e = 1$ and they are $-1$ and $0$, both excluded by
Proposition~\ref{prop:pell}. So the second chord is not a full chord of
$\hex(n)$, since the piece beyond it would be a chord piece; it ends on the
first, at a T-junction, and we use the coordinates of the proof of
Theorem~\ref{thm:defect3}, with the second cut on $z_1 = w$ and $\delta$ the
deviation of $P_1$. If $w < 0$, then $\delta \ge 4n$ by \eqref{eq:negw}, more
than $(\delta_{\min}(n) + 1)/2 \le \sqrt3\,n + 1$ (proof of
Corollary~\ref{cor:d3lower}). If $w \ge 0$, \eqref{eq:secondcut} gives
$2\delta + e = \gamma(x - n - 4w)$ with $\gamma = 3n - x \ge n + 1$: when $e$
is odd the left side is $\pm 1$, which $\gamma$ does not divide, and when $e$
is even it is $0$, so $4w = x - n$ and $x$ is as stated.

(b) If
$|x^2 - 3n^2| < (1 + \sqrt3)n/2$ for an integer $x$ in $(n, 2n)$, then
$|x - n\sqrt3| = |x^2 - 3n^2|/(x + n\sqrt3) < 1/2$, so every integer $x' \ne x$
in $(n, 2n)$ has $|x'^2 - 3n^2| = |x' - n\sqrt3|\,(x' + n\sqrt3) > (1 + \sqrt3)n/2$,
and $\delta_{\min}(n) = |x^2 - 3n^2|$. In the Pell family, $X$ and $N$ are odd, and for $N \ge 3$, so $X \ge 5$, the
pairs $(x, n) = (X, N)$, $(3N, X)$ and $(2X, 2N)$, with $x^2 - 3n^2 = -2$, $6$
and $-8$, satisfy $n < x < 2n$ and $|x^2 - 3n^2| < (1 + \sqrt3)n/2$; the
closest case is $8 < 3(1 + \sqrt3)$, at $(x, n) = (10, 6)$. Finally
$4 \mid 2X - 2N$ always, and $4 \mid 3N - X$ exactly when $4 \nmid X - N$, since
$(3N - X) + (X - N) = 2N \equiv 2 \pmod 4$.
\end{proof}

For $2 \le n \le 100$, Proposition~\ref{cor:twocuts} gives the 26 bold values of
Table~\ref{tab:d3} and shows $D_3(n) > \ceil{\tfrac32\,\delta_{\min}(n)}$ at
the other 73; it also gives $D_3(153) = 3$ and $D_3(306) = 12$.

\begin{proof}[Proof of the equality case of Theorem~\ref{thm:defect3}]
If $x^2 - 3n^2 = -2$ for a positive integer $x$ with $4 \mid x - n$, then
$n \ge 2$ gives $n < x < 2n$, and Proposition~\ref{thm:pellfamily}, with
$e = -2$, gives a partition of defect 3; so $D_3(n) = 3$ by the inequality of
Theorem~\ref{thm:defect3}. Conversely, let $D_3(n) = 3$. By
Corollary~\ref{cor:d3lower}, $\delta_{\min}(n) \le 2$. If
$\delta_{\min}(n) = 2$, its $x$ has $x^2 - 3n^2 = -2$, since
$x^2 - 3n^2 = 2$ is impossible modulo 3, and Proposition~\ref{cor:twocuts}(a)
gives $4 \mid x - n$. If $\delta_{\min}(n) = 1$, then $x^2 - 3n^2 = 1$, since
$-1$ is impossible modulo 3, and $-2$ is no chord deviation at this $n$:
$x^2 - 3n^2 = 1$ and $x'^2 - 3n^2 = -2$ would give $x^2 - x'^2 = 3$, so
$n = 1$. A partition of defect 3 has deviations $-1, -1, 2$ or $-2, 1, 1$,
and it is cut by two chords (Theorem~\ref{thm:structure}, Lemma~\ref{prop:mirror}
and Proposition~\ref{prop:ybound}); its chord pieces have deviation $1$, the only
chord deviation here of absolute value at most 2 (Proposition~\ref{prop:pell}), so the deviations are $-2, 1, 1$. A second full chord would cut off
a second trapezoid with the same number of strips, congruent to the first;
so the second cut ends on the first, and by \eqref{eq:negw} and
\eqref{eq:secondcut}, $\delta \in \{1, -2\}$ would need $2\delta + 1 = \pm 3$
to be a multiple of $\gamma \ge n + 1 \ge 5$. So $D_3(n) > 3$ when
$\delta_{\min}(n) = 1$.

The positive solutions of $x^2 - 3n^2 = -2$ are given by
$x + n\sqrt3 = (1 + \sqrt3)(2 + \sqrt3)^k$, $k \ge 0$
(Proposition~\ref{prop:pell}). From one to the next, $x - n$ changes by $2n$,
which is 2 modulo 4 as $n$ is odd, so $4 \mid x - n$ exactly for even $k$:
$(x, n) = (1, 1)$, $(19, 11)$, $(265, 153)$, $(3691, 2131)$,
$(51409, 29681), \dots$, each obtained from the one before by
$(x, n) \mapsto (7x + 12n,\ 4x + 7n)$, the multiplication by
$(2 + \sqrt3)^2 = 7 + 4\sqrt3$. Leaving out $n = 1$, these are
$n = 11, 153, 2131, 29681, \dots$, with $n_{j+1} = 14n_j - n_{j-1}$.
\end{proof}

In the family $e = +1$, $D_3(n) = 3n - x$
(Proposition~\ref{prop:families}): $D_3(n) = 5, 19, 71, 265$ at
$n = 4, 15, 56, 209$.

These observations compress into a conjectural exact formula. For a full-chord partition whose two chord pieces have $m_1 \le n$ and
$m_2 \le n$ strips, so that its chords have lengths $x = m_1 + n$ and
$x' = m_2 + n$, the area triple is $(x^2 - n^2,\ x'^2 - n^2,\ 8n^2 - x^2 - x'^2)$,
and we write $\mathrm{I}(x, x')$ for the difference of its largest and
smallest areas. For the T-partitions whose chord piece has $x - n \le n$
strips, we write $\mathrm{II}(x)$ for the smallest such difference over their
second cuts,
congruence ignored (computable from $F$
as in the proof of Theorem~\ref{thm:defect3}). Let
$x_- = \floor{n\sqrt3}$ and $x_+ = x_- + 1$; for $n = 2, 3$, where $x_+ = 2n$,
the two terms with $x_+$ are left out.

\begin{conjecture}[exact formula]\label{conj:exact}
For all $n \ge 2$,
\[
D_3(n) = \min\big(\ \mathrm{II}(x_-),\ \mathrm{II}(x_+),\ \mathrm{I}(x_-, x_+)\ \big).
\]
\end{conjecture}

For $n \ge 4$ the term $\mathrm{I}(x_-, x_+)$ is the defect of the partition
of Proposition~\ref{prop:parallel}, which is below $12n - 5$; so no
Y-partition attains $D_3(n)$ (Proposition~\ref{prop:ybound}, together with
$D_3(3) = 8 < 31$ from Table~\ref{tab:d3}, and Lemma~\ref{prop:mirror} at
$n = 2$). By Theorem~\ref{thm:structure}, the conjecture therefore follows
from two assertions. (a) Every chord piece of an optimal two-chord partition
has fewer than $n$ strips and a chord of length $x_-$ or $x_+$, the two
integers next to $n\sqrt3$. (b) In T-partitions the best second cut never
gives two congruent pieces, and in full-chord partitions congruence matters
only through $x \ne x'$. The formula gives every computed value (Appendix~\ref{app:comp}), for
$2 \le n \le 300$ and $n = 306, 571$;
where the bound of Corollary~\ref{cor:d3lower} is attained, the value is
proved (Proposition~\ref{cor:twocuts}).

What does the second cut cost when it cannot halve the rest?
By~\eqref{eq:secondcut} the answer depends only on how far $x - n$ is from a
multiple of 4. Lemma~\ref{lem:bestcut} gives $\mathrm{II}(x)$ in closed form,
and Proposition~\ref{prop:families} applies it to the members of the two Pell
families that Theorem~\ref{thm:defect3} leaves aside. Both are new.

\begin{lemma}[the best second cut]\label{lem:bestcut}
Let $n \ge 2$, let $x$ be an integer with $n < x < 2n$, and put
$e = x^2 - 3n^2$ and $\gamma = 3n - x$. Let $\rho \in \{0, 1, 2\}$ be the distance
from $x - n$ to the nearest multiple of $4$. Then
\[
\mathrm{II}(x) = \max\bigl(\gamma\rho,\ \tfrac12\,(3|e| + \gamma\rho)\bigr),
\]
and this value is attained by a second cut whose three pieces have the
deviations $e$, $(\pm\gamma\rho - e)/2$ and $(\mp\gamma\rho - e)/2$, for one
choice of the signs.
\end{lemma}

\begin{proof}
We use the coordinates of the proof of Theorem~\ref{thm:defect3}: the chord
piece is $P_0 = \hex(n) \cap \{z_2 \ge \alpha\}$ with $\alpha = 2n - x$, the
second cut lies on $z_1 = w$ with $|w| \le n - 1$ and $|\alpha + w| \le n - 1$,
and $\delta$ is the deviation of $P_1$. Put $G = 2\delta + e$. The three
deviations are $e$, $(G - e)/2$ and $-(G + e)/2$; their differences are $G$,
$(3e - G)/2$ and $(3e + G)/2$, so the largest area exceeds the smallest by
\[
\max\bigl(|G|,\ \tfrac12\,(3|e| + |G|)\bigr),
\]
which increases with $|G|$. If $w \ge 0$, then $G = \gamma(x - n - 4w)$
by~\eqref{eq:secondcut}, and $w$ runs over $0 \le w \le x - n - 1$. Here
$|x - n - 4w| \ge \rho$, with equality at $w = (x - n - k)/4$, where
$k \in \{0, 1, -1, 2\}$ is congruent to $x - n$ modulo $4$; this $w$ is in the
range: $k \le x - n$, and $w \le x - n - 1$ because
$x - n + 1 \le 4(x - n - 1)$ when $x - n \ge 2$, while $w = 0$ when
$x - n = 1$. If $w < 0$, the term $w^2$ of $F$ gives
$G = \gamma(x - n) + 2|w|(2\gamma - |w|) > \gamma(x - n) \ge \gamma\rho$, as
$|w| < n < \gamma$. So the least value of $|G|$ is $\gamma\rho$.
\end{proof}

When $4 \mid x - n$ the second cut costs nothing: $\mathrm{II}(x) = \tfrac32 |e|$,
the least defect that a chord piece of deviation $e$ allows (proof of
Corollary~\ref{cor:d3lower}), attained by the cut of
Proposition~\ref{thm:pellfamily}. Otherwise $\mathrm{II}(x) \ge \gamma > n$,
however small $e$ is: a chord piece close to the perfect share is not
enough. The family $x^2 - 3n^2 = 1$ shows it. Its chord piece misses the
perfect share by a single unit triangle, the least possible, but $x - n$ is
odd, and the defect is of the order of $n$.

\begin{proposition}[the other Pell families]\label{prop:families}
Let $x^2 - 3n^2 = e$ in positive integers, and $\gamma = 3n - x$.
\begin{enumerate}
\item[(a)] If $e = 1$ and $n \ge 4$, then $D_3(n) = \gamma$.
\item[(b)] If $e = -2$, $n \ge 3$ and $4 \nmid x - n$, then $D_3(n) = 2\gamma$.
\end{enumerate}
\end{proposition}

\begin{proof}
In both cases $n < x < 2n$ (Proposition~\ref{prop:pell}), so
$n + 1 \le \gamma < 2n$. In (a), $x - n$ is odd, as $e$ is, so $\rho = 1$; in
(b), $x$ and $n$ are odd (a square is $0$ or $1$ modulo $4$), so $x - n \equiv 2 \pmod 4$ and $\rho = 2$. As
$\gamma\rho > 3|e|$, Lemma~\ref{lem:bestcut} gives $\mathrm{II}(x) = \gamma\rho$,
attained by a T-partition with the deviations $1$ and $(\pm\gamma - 1)/2$ in
(a), and $-2$ and $1 \pm \gamma$ in (b). These are three different numbers,
as $\gamma \ge 4$, so the pieces are pairwise non-congruent and
$D_3(n) \le \gamma\rho$.

Conversely, take a partition into three pairwise non-congruent pieces of
defect $D \le \gamma\rho$. In (b), $x \ge 5n/3$, as $n \ge 3$, so
$\gamma\rho = 2\gamma \le 8n/3$; in (a), $\gamma\rho < 2n$. So $D < 12n - 5$,
and the partition is cut by two chords (Theorem~\ref{thm:structure},
Lemma~\ref{prop:mirror} and Proposition~\ref{prop:ybound}). A chord piece of
deviation $e'$ forces $D \ge \tfrac32 |e'|$ (proof of
Corollary~\ref{cor:d3lower}). If it has at least $n$ strips, then
$|e'| \ge n^2$ and $D \ge \tfrac32 n^2 > 8n/3$. Otherwise
$e' = x'^2 - 3n^2$ with $n < x' < 2n$, and if $x' \ne x$, then
$|e' - e| \ge 2x - 1$, so $|e'| \ge 2x - 1 - |e|$: in (a),
$D \ge 3x - 3 > 3n - x$, as $x > n$; in (b), $D \ge 3x - \tfrac92 > 6n - 2x$, as
$5x \ge 25n/3 > 6n + \tfrac92$. Both contradict $D \le \gamma\rho$, so every
chord piece has $x - n$ strips. Two full chords would then cut off two
congruent trapezoids; so the second cut ends on the first, and
$D \ge \mathrm{II}(x) = \gamma\rho$.
\end{proof}

With Theorem~\ref{thm:defect3}, this gives $D_3(n)$ at every $n \ge 2$ of the
two families $x^2 - 3n^2 = 1$ and $x^2 - 3n^2 = -2$. With
Lemma~\ref{lem:bestcut}, the formula of Conjecture~\ref{conj:exact} is
explicit, and what remains to prove are the assertions (a) and (b) above.

\section{No Perfect Four-Piece Partition, for Any \texorpdfstring{$n$}{n}}\label{sec:four}

We return to perfect partitions and prove Theorem~\ref{thm:four}. As for three pieces, we first find the forms that a partition can take, with
the network and the angle count of Section~\ref{sec:three}
(Proposition~\ref{thm:fourforms}), and then rule out a perfect partition form by
form, using only the chords of Section~\ref{sec:count} and the wedges of
Section~\ref{sec:ycase}. Four equal areas alone do occur
(Remark~\ref{rem:fourequal}), so the proof must use non-congruence.
Proposition~\ref{thm:fourforms} and Theorem~\ref{thm:four} are new.

\subsection{The four forms}

\begin{proposition}[structure of four-piece partitions]\label{thm:fourforms}
Every partition of $\hex(n)$ into four convex polyiamonds has one of the
following forms (Figure~\ref{fig:fourforms}).
\begin{enumerate}
\item[(i)] Chord. The network contains a chord.
\item[(ii)] Two Y-junctions. The only junctions are two Y-junctions, joined
by an edge, and the network consists of this edge and four edges that end on
the boundary.
\item[(iii)] A Y-junction and a T-junction. The only junctions are a
Y-junction and a T-junction, joined by an edge that is one of the two
opposite edges of the T-junction, and the network consists of this edge and
four edges that end on the boundary.
\item[(iv)] Pinwheel. The only junctions are three T-junctions, at the
corners of a lattice triangle $K$ that is a piece. At each corner the third
edge extends a side of $K$ to the boundary, and each side is extended at
exactly one of its ends.
\end{enumerate}
\end{proposition}

\begin{proof}
Every junction has degree three or four. The angles at a junction of degree
four are $60^\circ, 60^\circ, 60^\circ, 180^\circ$ or $60^\circ, 60^\circ, 120^\circ, 120^\circ$,
in some order; in either case the angles of some consecutive pieces add up
to $180^\circ$, so two of its edges are opposite. With $V_3$ and $V_4$ the
numbers of junctions of degree three and four,
Lemma~\ref{lem:anglecount} gives $\nu + V_3 + 2V_4 = 6$ and $\nu \ge 3$, so that
$(\nu, V_3, V_4)$ is one of $(6, 0, 0)$, $(5, 1, 0)$, $(4, 0, 1)$, $(4, 2, 0)$,
$(3, 1, 1)$ and $(3, 3, 0)$. An edge with both ends on the boundary is a chord,
form (i), so assume that there is none. Then every end on the boundary
belongs to an edge from a junction, and counting the ends of edges at the
junctions gives $3V_3 + 4V_4 = \nu + 2E$, where $E$ is the number of edges
between two junctions.

For $(6, 0, 0)$ and $(5, 1, 0)$, $3V_3 + 4V_4 < \nu$, which contradicts
$3V_3 + 4V_4 = \nu + 2E \ge \nu$. For $(4, 0, 1)$, $E = 0$, so all four edges
at the junction end on the boundary, and two opposite ones form a chord. For
$(3, 1, 1)$, $E = 2$, which two junctions cannot have.

For $(4, 2, 0)$, $E = 1$: the two junctions are joined by an edge, and the four
other edges end on the boundary. A T-junction whose two opposite edges both
end on the boundary gives a chord, and so do two T-junctions for which the
edge is one of the opposite edges at each. What remains is form (ii) or form
(iii).

For $(3, 3, 0)$, $E = 3$: the three junctions are joined pairwise, and each
sends one more edge to the boundary. They are not collinear, since an edge
contains no junction in its interior, so the three edges bound a triangle
$K$, with sides on lattice lines and angles of $60^\circ$. The edge that a
corner sends to the boundary has a lattice direction, so it does not point
into the open angle of $K$ at that corner, and it meets the convex set $K$
only at the corner. Hence the interior of $K$ is a component of the interior
of $\hex(n)$ minus $N$, and $K$ is a piece. At each corner the two other pieces
have angles of $180^\circ$ and $120^\circ$, so the corner is a T-junction whose
opposite edges are a side of $K$ and its extension. A side extended at both
ends lies in a chord, form (i); otherwise each side is extended at exactly
one end, form (iv).
\end{proof}

\subsection{Two lemmas on equal areas}

\begin{lemma}[two Y-junctions]\label{lem:twoY}
In a partition of form (ii) (Figure~\ref{fig:fourforms}(ii)), the two edges
that end on the boundary at
either Y-junction bound a sector of $120^\circ$ whose intersection with
$\hex(n)$ is a piece, the \emph{outer piece} at that junction. If the two
outer pieces have equal areas, a reflection of $\hex(n)$ maps one onto the
other.
\end{lemma}

\begin{proof}
Apply a symmetry of the hexagon so that the edge between the junctions
leaves one of them, $y = (p, q, -p-q)$ (here $p$ and $q$ are any integers), in
the direction $0^\circ$, and ends at the other, $y' = y + \kappa(1, 0, -1)$ with
$\kappa \ge 1$; the other edges have the
directions $120^\circ$ and $240^\circ$ at $y$, and $60^\circ$ and $300^\circ$ at $y'$.
Apart from $y$, the edge and the edges at $y'$ lie in $\{z_1 > p\}$; apart from
$y'$, the edge and the edges at $y$ lie in $\{z_1 < p + \kappa\}$. So the outer
pieces are
\[
P = \hex(n) \cap \{z_1 \le p,\ z_3 \ge -p-q\}, \qquad
P' = \hex(n) \cap \{z_1 \ge p+\kappa,\ z_3 \le -p-q-\kappa\},
\]
that is, $P = \hex(n) \cap W_2$ for the class-A wedges at $y$
(Lemma~\ref{lem:wedges}), and $P'$ is the sector of $120^\circ$ at $y'$
between the directions $300^\circ$ and $60^\circ$, cut by $\hex(n)$, whose
image under central inversion is $\hex(n) \cap W_2$ for the class-A wedges
at $-y'$. Put
$\Phi(\lambda, \mu) = 2\lambda\mu - \max(\lambda-n, 0)^2 - \max(\mu-n, 0)^2$, which is
$F(n-\lambda, \mu-n)$
in the notation of Proposition~\ref{prop:closed}. That proposition and the
symmetry of $\Phi$ give
\begin{gather*}
|P| = \Phi(\lambda, \mu), \qquad \lambda = n + p, \quad \mu = n + p + q,\\
|P'| = \Phi(\lambda', \mu'), \qquad \lambda' = n - p - \kappa, \quad \mu' = n - p - q - \kappa,
\end{gather*}
four numbers in $[1, 2n - 1]$, since $y$ and $y'$ are interior, with
$\lambda + \lambda' = \mu + \mu' = 2n - \kappa$. For integers $\lambda, \mu \ge 1$ the
difference $\Phi(\lambda+1, \mu+1) - \Phi(\lambda, \mu)$ is $2(\lambda + \mu + 1)$ if
$\lambda, \mu < n$, it is $2\mu + 2n + 1$ if $\mu < n \le \lambda$ (and symmetrically),
and it is $4n$ if $\lambda, \mu \ge n$; so $\Phi$ increases strictly along the diagonal. As $\Phi$ is
symmetric, $|P'| = \Phi(\mu', \lambda') = \Phi(\lambda + \omega, \mu + \omega)$ with
$\omega = 2n - \kappa - \lambda - \mu$, where $\lambda + \omega = \mu' \ge 1$ and
$\mu + \omega = \lambda' \ge 1$. So $|P'| = |P|$ forces $\omega = 0$, that is,
$\kappa = -(2p + q)$, and then the reflection $z \mapsto (z_3, z_2, z_1)$ of
$\hex(n)$ maps $y$ to $(-p-q, q, p) = y'$ and
$P = \hex(n) \cap \{z_1 \le p,\ z_3 \ge -p-q\}$ onto
$\hex(n) \cap \{z_3 \le p,\ z_1 \ge -p-q\} = P'$.
\end{proof}

\begin{lemma}[halving a half hexagon]\label{lem:halfhex}
Let $H^+ = \hex(n) \cap \{z_2 \ge 0\}$. A lattice line through the interior of
$H^+$ cuts it into two parts of area $3n^2/2$ if and only if $4 \mid n$ and the
line is $\{z_1 = -n/4\}$ or $\{z_3 = -n/4\}$. The reflection
$z \mapsto (z_3, z_2, z_1)$ preserves $H^+$ and maps the first cut onto the
second.
\end{lemma}

\begin{proof}
The line $\{z_2 = c\}$, $0 < c < n$, cuts off $n - c$ strips of $\hex(n)$, of area
$(n-c)(3n-c) = (2n-c)^2 - n^2$ (Lemma~\ref{lem:chord}), which is $3n^2/2$ only if
$2(2n-c)^2 = 5n^2$, which would make $\sqrt{10}$ rational. For
$-n < c \le 0$ the part $H^+ \cap \{z_1 \le c\}$ is the parallelogram
$\{-n \le z_1 \le c,\ 0 \le z_2 \le n\}$, since there the other constraints
of $\hex(n)$ hold; its sides are $n + c$ and $n$, and its area $2n(n+c)$ is
$3n^2/2$ exactly when $c = -n/4$. For
$0 < c < n$ the part
$H^+ \cap \{z_1 \ge c\} = \{z_1 \ge c,\ z_2 \ge 0,\ z_3 \ge -n\}$ is a lattice
triangle of side $n - c$, of area $(n-c)^2$, and $2(n-c)^2 = 3n^2$ would make
$\sqrt6$ rational. The lines $\{z_3 = c\}$ are the images of the lines $\{z_1 = c\}$
under the reflection, which preserves $H^+$.
\end{proof}

\subsection{Proof of Theorem~\ref{thm:four}}

\begin{proof}
Suppose that four pairwise non-congruent pieces of equal area partition
$\hex(n)$. Then $4 \mid 6n^2$, so $n$ is even and each piece has area $3n^2/2$.
We go through the forms of Proposition~\ref{thm:fourforms}.

\emph{Form (i).} Each piece lies on one side of the chord. If a side held a
single piece, that piece would be a chord piece, and by Lemma~\ref{lem:chord}
its area would be $C(m) = (m+n)^2 - n^2$ for some $1 \le m \le n$, or
$6n^2 - C(m) \ge 3n^2$; but $C(m) = 3n^2/2$ means $2(m+n)^2 = 5n^2$, which
would make $\sqrt{10}$ rational. So each side holds two pieces and has area $3n^2 = C(n)$: the
chord is central, say $\{z_2 = 0\}$ after a symmetry, and the sides are $H^+$
and $-H^+$. The two pieces in $H^+$ partition this convex region; by the
argument of Lemma~\ref{lem:twopiece} their interface is cut out by a lattice
line through the interior of $H^+$, and it cuts
$H^+$ into two parts of area $3n^2/2$. By Lemma~\ref{lem:halfhex} this needs
$4 \mid n$, and each of the two pieces is congruent to the parallelogram
$Q = H^+ \cap \{z_1 \le -n/4\}$, of sides $n$ and $3n/4$, or to the trapezoid
$Q' = H^+ \cap \{z_1 \ge -n/4\}$, with parallel sides $5n/4$ and $n/4$.
Central inversion maps the two pieces in $-H^+$ onto two parts that halve
$H^+$ along a lattice line, so each of them is also congruent to $Q$ or to
$Q'$. Four pieces in at most two congruence
classes include two congruent ones.

\emph{Form (ii).} The outer pieces have equal areas, so a reflection maps
one onto the other (Lemma~\ref{lem:twoY}).

\emph{Form (iii).} Let $y$ be the Y-junction. The edge from $y$ to the
T-junction continues, on the same ray from $y$, to the boundary. The third edge of the T-junction leaves this ray at $60^\circ$ or
$120^\circ$, so it points into one of the two sectors of $120^\circ$ at $y$
that border the ray and, starting on the ray, it stays in that sector
(Figure~\ref{fig:fourforms}(iii)). The other
two sectors at $y$ contain no other part of the network, so they meet
$\hex(n)$ in two pieces of the Y-partition at $y$. These have equal areas, so
they are congruent, by Lemma~\ref{lem:equalwedges} if $y \ne O$ and by
Lemma~\ref{prop:mirror} if $y = O$.

\emph{Form (iv).} The piece $K$ is a lattice triangle of some side $s$, of
area $s^2$, and $2s^2 = 3n^2$ would make $\sqrt6$ rational.
\end{proof}

\begin{remark}\label{rem:fourequal}
In $\hex(4)$ the central chord
$\{z_2 = 0\}$, with the chords $\{z_1 = -1\}$ of $H^+$ and $\{z_1 = 1\}$ of $-H^+$,
cuts out the pieces $Q$, $Q'$, $-Q$ and $-Q'$ of the proof, each of area 24,
congruent in pairs.
\end{remark}

Two or three pieces are never perfect (Lemma~\ref{lem:twopiece} and
Proposition~\ref{prop:noperfect3}), nor are four (Theorem~\ref{thm:four}), so:

\begin{corollary}\label{cor:r5}
For every $n$, a perfect partition of $\hex(n)$ has at least five pieces.
\end{corollary}

\section{No Perfect Partition for \texorpdfstring{$n \le 38$}{n <= 38}}\label{sec:perfect}

By Corollary~\ref{cor:r5} a perfect partition of $\hex(n)$ has $r \ge 5$
pieces, each of area $k = 6n^2/r$. For $r \ge 5$ we have no proof, only an
exhaustive search, which we ran for every $n \le 38$.

\begin{obs}\label{prop:noperfect20}
An exhaustive computer search shows that $\Stri(n) \ge 1$ for every
$n \le 38$.
\end{obs}

A perfect partition into $r$ pieces of area $k$ needs
\begin{itemize}
\item[(N1)] $r \mid 6n^2$,
\item[(N2)] $c(k) \ge r$,
\item[(N3)] $c_{\mathrm{fit}}(k, n) \ge r$, where $c_{\mathrm{fit}}(k, n) \le c(k)$
is the number of convex polyiamonds of area $k$, up to congruence, that fit
in $\hex(n)$.
\end{itemize}
For each $n$, most values of $r$ are eliminated by (N1)--(N3). For instance,
for $n = 3$ (area 54) every $r \ge 3$ is eliminated. The case $r = 3$, say,
needs three shapes of area 18; there are exactly three, and one of them, the
parallelogram $(0,1,9,0,1,9)$ with dimensions $1 \times 9$, does not fit in
$\hex(3)$, which has diameter 6. Only $r = 2$ survives, and
Lemma~\ref{lem:twopiece} excludes it.

We searched each surviving pair $(r, k)$ exhaustively: every convex
polyiamond of area $k$ that fits is placed in $\hex(n)$ in every position and
orientation, and a backtracking search looks for an exact cover of $\hex(n)$
by placed pieces, at most one from each congruence class. The program that
builds the pieces from lattice half-planes searches every $n \le 38$; the one
that builds them as closed lattice walks, every $n \le 23$
(Appendix~\ref{app:comp} describes both); and a third program, written
independently from the definitions, every $14 \le n \le 38$. None finds a
cover, and for $6 \le n \le 38$ the programs search the same pairs with the
same numbers of placed pieces. There are 187 pairs for $3 \le n \le 38$,
those with $r \le 4$ included as a check; the largest search is at $n = 36$,
for eighteen pieces of area 432, with about $1.6 \cdot 10^{11}$ nodes. For
$n \le 2$ there is nothing to search: every $r \ge 5$ fails (N1) or (N2), as
$c(1) = c(2) = c(3) = 1$ and $c(4) = 2$, and Corollary~\ref{cor:r5} settles
$r \le 4$.

\section{Exact Values of \texorpdfstring{$\Stri(n)$}{S(n)} for \texorpdfstring{$n \le 12$}{n <= 12}}\label{sec:upper}

\begin{figure}[htbp]
\centering
\includegraphics{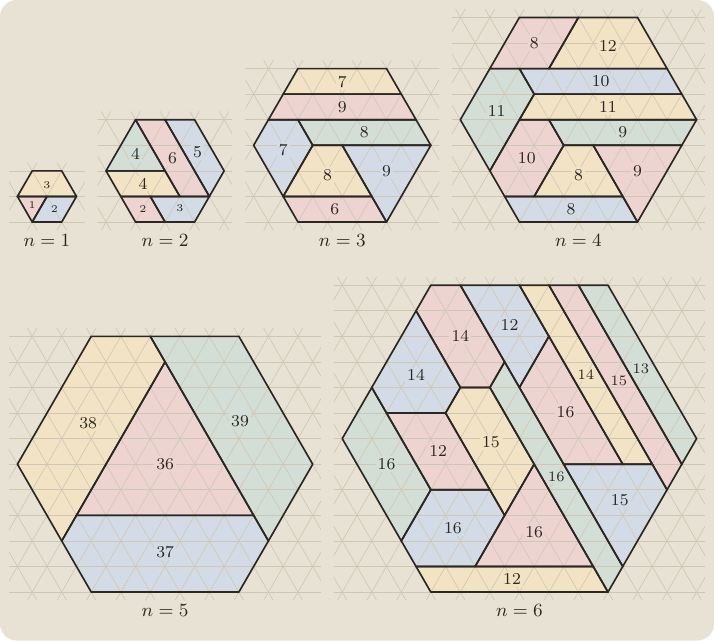}
\caption{Optimal partitions of $\hex(n)$ for $1 \le n \le 6$, of defects 2, 4, 3, 4,
3 and 4 (Table~\ref{tab:values}, Observation~\ref{prop:upper}). Each piece is labeled with its area, and
pieces of equal area are not congruent. The colors only separate
neighboring pieces.}
\label{fig:optimal16}
\end{figure}

\begin{figure}[tbp]
\centering
\includegraphics{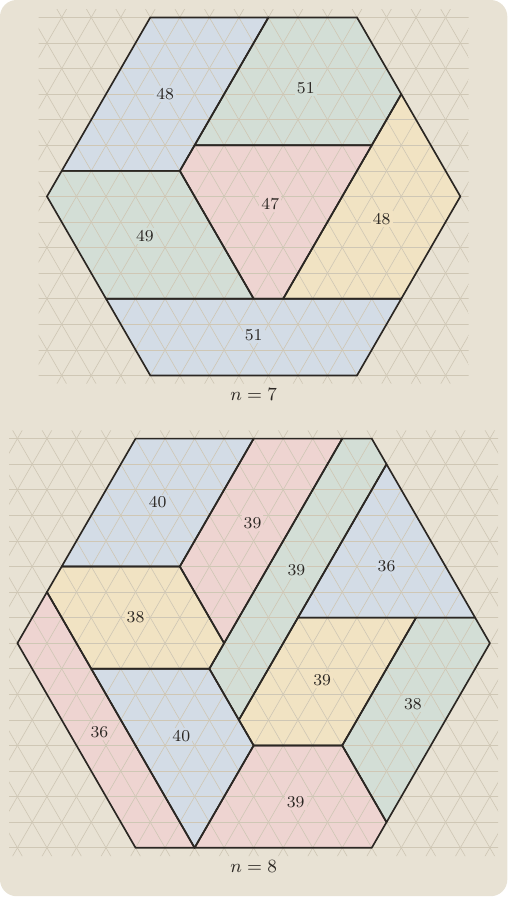}
\caption{Optimal partitions of $\hex(7)$, into six pieces, and of
$\hex(8)$, into ten (Table~\ref{tab:values}, Observation~\ref{prop:upper}), each piece labeled with its
area. Both have defect 4.}
\label{fig:optimal78}
\end{figure}

\begin{figure}[tbp]
\centering
\includegraphics{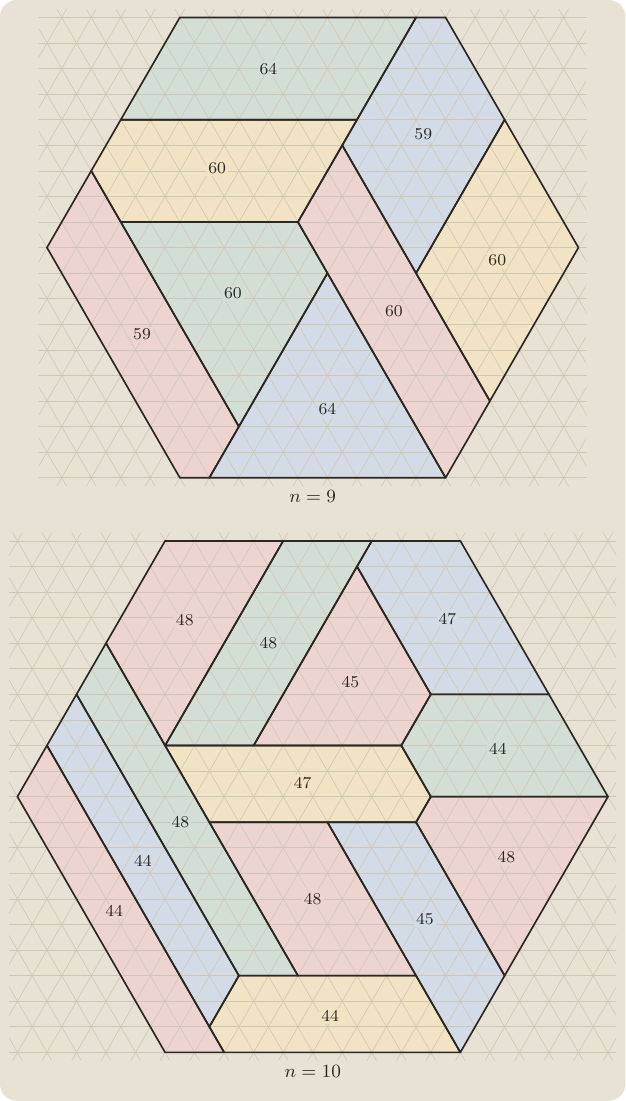}
\caption{Optimal partitions of $\hex(9)$, into eight pieces, of defect 5,
the largest for $n \le 12$, and of $\hex(10)$, into
thirteen, of defect 4 (Table~\ref{tab:values}, Observation~\ref{prop:upper});
pieces labeled by area.}
\label{fig:optimal910}
\end{figure}

Section~\ref{sec:perfect} shows that the defect is never zero for
$n \le 38$. Here we find its minimum, $\Stri(n)$, for $n \le 12$: the
partitions of Table~\ref{tab:values}, drawn in
Figures~\ref{fig:defect3}, \ref{fig:optimal12}, \ref{fig:optimal16},
\ref{fig:optimal78} and~\ref{fig:optimal910} and checked by machine (Appendix~\ref{app:comp}), give
the upper bounds, and an
exhaustive search over all partitions shows that they are optimal.

\begin{obs}[exact values of $\Stri(n)$]\label{prop:upper}
For $n = 1, \dots, 12$ the values of $\Stri(n)$, computed by the exhaustive
search of this section, are
$2, 4, 3, 4, 3, 4, 4, 4, 5, 4, 3, 2$.
\end{obs}

\begin{table}[htbp]
\caption{The values of $\Stri(n)$ for $1 \le n \le 12$, from the exhaustive
searches of Observation~\ref{prop:upper}, each with one partition that attains it: the number $r$ of its pieces and their
areas, which add up to the area $6n^2$ of $\hex(n)$. These partitions
are drawn in Figures~\ref{fig:optimal16} to~\ref{fig:optimal910} ($n \le 10$),
Figure~\ref{fig:defect3} ($n = 11$) and Figure~\ref{fig:optimal12} ($n = 12$). The number $r$ is that
of the partition shown: $\hex(2)$, for instance, also has optimal
partitions into four pieces.}
\label{tab:values}
\centering
\begin{tabular}{@{}rrcrl@{}}
\toprule
$n$ & $6n^2$ & $\Stri(n)$ & $r$ & Piece areas of an optimal partition \\
\midrule
1 & 6 & 2 & 3 & 1, 2, 3 \\
2 & 24 & 4 & 6 & 2, 3, 4, 4, 5, 6 \\
3 & 54 & 3 & 7 & 6, 7, 7, 8, 8, 9, 9 \\
4 & 96 & 4 & 10 & 8, 8, 8, 9, 9, 10, 10, 11, 11, 12 \\
5 & 150 & 3 & 4 & 36, 37, 38, 39 \\
6 & 216 & 4 & 15 & 12, 12, 12, 13, 14, 14, 14, 15, 15, 15, 16, 16, 16, 16, 16 \\
7 & 294 & 4 & 6 & 47, 48, 48, 49, 51, 51 \\
8 & 384 & 4 & 10 & 36, 36, 38, 38, 39, 39, 39, 39, 40, 40 \\
9 & 486 & 5 & 8 & 59, 59, 60, 60, 60, 60, 64, 64 \\
10 & 600 & 4 & 13 & 44, 44, 44, 44, 45, 45, 47, 47, 48, 48, 48, 48, 48 \\
11 & 726 & 3 & 3 & 240, 243, 243 \\
12 & 864 & 2 & 4 & 215, 216, 216, 217 \\
\bottomrule
\end{tabular}
\end{table}

It remains to show that no partition has smaller defect. The search is that
of Section~\ref{sec:perfect}, with the single area widened to a range of
areas; we describe it for $n = 3$, where defect at most 2 has to be ruled
out.

Suppose that a partition of $\hex(3)$ has defect at most 2, and let $A$
be the area of its smallest piece. Then every piece has area $A$,
$A + 1$ or $A + 2$. We call $[A, A + 2]$ a \emph{window}. Since $1 \le A \le 53$, there are 53 windows (we do not use that $A \le 27$).

There are 64 congruence classes of convex polyiamonds that fit in
$\hex(3)$, not counting $\hex(3)$ itself, and they can be placed in
$\hex(3)$ in 2067 ways. Some windows can be ruled out at once: we check whether 54 can be written as a sum
of areas from the window, each area $k$ used at most as many times as there
are classes of area $k$ among these 64. We call this the
\emph{area check}. It rules out 47 of the 53 windows. In each of the 6
others we search by backtracking for an exact cover of $\hex(3)$ by
placed pieces of the window, with at most one piece from each class. No
exact cover exists. So $\Stri(3) \ge 3$.

For the other values of $n$ the search is the same. Let $v$ be the value
given for $n$ in Observation~\ref{prop:upper}. A partition of defect at
most $v - 1$ would be an exact cover of $\hex(n)$ by pieces of one of the
windows $[A, A + v - 1]$. No exact cover exists in any of the windows
that pass the area check; Table~\ref{tab:search} in
Appendix~\ref{app:comp} gives the size of the search for each $n$.
So $\Stri(n) \ge v$ for every $n \le 12$.

We implemented the search twice, independently (Appendix~\ref{app:comp}); for
every $n \le 12$ the two implementations find the same numbers of classes
and of placements, rule out the same windows, and find no exact cover in
the others. We stopped at $n = 12$: at $n = 13$ the search did not finish.

For $n \le 7$ we also listed all the optimal partitions, by continuing
the search described above in the windows $[A, A + \Stri(n)]$ until
every exact cover is found. Up to the symmetries of the hexagon there
are 1, 20, 9, 8, 1, 32 and 3 of them for $n = 1, \dots, 7$. Every optimal partition of $\hex(3)$ has seven pieces, and every
optimal partition of $\hex(4)$ has ten. For $n = 6$ they all use the
same fifteen pieces. For $n = 7$ there are three: the one of
Figure~\ref{fig:optimal78}, a second one with six pieces of the same
areas, and one with nine pieces, of areas 31, 31, 32, 32, 32, 32, 34,
35, 35.

For $6 \le n \le 10$ the minimum defect with at most five pieces is 6, 7, 8,
13 and 8. Here the search is the one described above, restricted to the
pieces of area larger than $n^2$. A partition by such pieces has at most five
of them, since six have total area larger than $6n^2$. Conversely, a
partition into at most five pieces with defect $D < n^2/4$ uses only such
pieces: its smallest piece, of area $A$, and the others, at most four and of
area at most $A + D$, give $6n^2 \le 5A + 4D$, so $A \ge (6n^2 - 4D)/5 > n^2$. Each value
found is below $n^2/4$, hence the minimum over all partitions into at most
five pieces, and it is larger than $\Stri(n)$. So every optimal partition of
these hexagons has at least six pieces, and for
$2 \le n \le 12$ three pieces reach $\Stri(n)$ only at $n = 11$
(Tables~\ref{tab:d3} and~\ref{tab:values}). At $n = 11$ the optimum is
attained by the partition of Proposition~\ref{thm:pellfamily}
(Figure~\ref{fig:defect3}), and at $n = 12$ by that of
Corollary~\ref{cor:defect2r4} (Figure~\ref{fig:optimal12}).

\FloatBarrier
\section{A Challenge and Open Problems}\label{sec:open}

Two questions remain: whether a perfect partition exists, and whether the
defect stays bounded.

\begin{question}[a challenge]\label{conj:S1}
Is there an $n$ for which $\hex(n)$ has a perfect partition?
\end{question}

We pose this question as a challenge, to human and AI-driven agents alike:
find a perfect partition, or prove that there is none. By Corollary~\ref{cor:r5} and
Observation~\ref{prop:noperfect20}, a perfect partition has at least five
pieces and fills a hexagon of side at least 39. We do not conjecture an
answer. We do think that a perfect partition is more plausible here than on
the square grid. Our reasons come from the results of this paper.

\emph{What the lattice misses.} Let the two cuts of
Proposition~\ref{thm:pellfamily} leave the lattice: take the chord of length
$x = \sqrt3\,n$, that is $\alpha = (2 - \sqrt3)\,n$, and the second cut at
$\beta = (x - n)/4$. The areas computed in the proof of that proposition are
polynomials in $n$, $\alpha$ and $\beta$, and now $e = 0$: the trapezoid and
the two pentagons have area $2n^2$ each, and the two pentagons are not
congruent, by the same comparison of their sides. So the hexagon of side $n$
is cut into three pairwise non-congruent convex polygons of equal area, with
sides in the lattice directions; the square needs seven
rectangles~\cite{dalfo2021decompositions}. Theorem~\ref{thm:defect3} measures
how well the lattice can imitate this partition: for $n \ge 2$, the defect is 3
exactly when $x^2 - 3n^2 = -2$ for a positive integer $x$, so that $\sqrt3\,n$
is nearly an integer, and $x - n$ is a multiple of 4.

Four pieces repeat this with $\sqrt{10}$. In the partition of
Corollary~\ref{cor:defect2r4}, take the chord of length
$x = \tfrac12\sqrt{10}\,n$: the four areas are then $\tfrac32 n^2$ each, and
the pieces, three trapezoids with legs $x - n$, $2n - x$ and $n$ and a
parallelogram, are pairwise non-congruent. The lattice follows this
partition when $n = 2m$ and $10m^2 + 1$ is a square, with defect 2, and for
these $n$ four pieces can do no better.

So the same thing happens twice. A perfect partition exists with real cuts;
one quadratic irrational keeps it off the lattice; a Pell equation brings the
lattice close to it, to defect 3 with three pieces, the least possible for
$n \ge 2$, and to defect 2 with four, the least possible for even $n$; and it
does so for the first time at
$n = 11$ and at $n = 12$, the two hexagons of Figures~\ref{fig:defect3}
and~\ref{fig:optimal12}. The pieces went from three to four and the defect
from 3 to 2. We do not know what five pieces do: neither the forms of a
partition into five pieces, nor the irrational numbers, if any, that their
equal-area equations carry.

\emph{A perfect partition is a rational point.} In each form of
Theorem~\ref{thm:structure} and Proposition~\ref{thm:fourforms}, a partition
into $r$ pieces is given by at most $r - 1$ positions of cuts, and equal
areas are $r - 1$ equations in these positions, quadratic on each of finitely
many ranges, since the area of a convex polyiamond is a quadratic polynomial
in its sides. For three and for four
pieces we found that no rational solution has pairwise non-congruent pieces:
the equations force $\sqrt3$ for three pieces, $\sqrt6$ or $\sqrt{10}$ for
four, or two congruent pieces.
In these terms a perfect partition is a rational solution of such equations,
for some number of pieces and some arrangement of the cuts, with pairwise
non-congruent pieces: the equations are homogeneous in $n$ and the positions
of the cuts together, so a rational solution can be scaled to a lattice one. For rectangles in a square the same reading
gives the bound of nine pieces~\cite[Corollary~6.1]{dalfo2021decompositions}.
We see no reason why irrationality should persist as the number of pieces
grows, and the arrangements start earlier here than for rectangles: three
pieces already admit a solution with real cuts, against seven.

\emph{The shapes are many.} A perfect partition into $r$ pieces needs $r$
shapes of one area $k$. There are $\ceil{\tau(k)/2} = k^{o(1)}$ rectangles of
area $k$, where $\tau(k)$ is the number of divisors of $k$: 10 rectangles of
area 2000 against $c(2000) = 143$ convex polyiamonds. A lower bound
$c(k) \ge \sqrt{k}/3$ is stated without proof in~\cite{oeisA096004} (Tian, 2020);
we prove none that grows with $k$. A count does not show that the shapes can be packed, but
for the square the count alone already excludes every prime $n$, by the
analogue of condition (N2) of Section~\ref{sec:perfect}.

Reading a perfect partition as a rational point suggests a way to raise the
bound of five pieces, for every $n$ at once
and by machine: list the forms of a partition into $r$ pieces, with the angle
count of Lemma~\ref{lem:anglecount}, which holds for any number of pieces;
solve the equal-area equations of each form; and test their solutions for
rationality and for congruent pieces. A form whose equations have a rational
solution with pairwise non-congruent pieces would give a perfect partition; a
form whose equations are dependent would give a family of solutions, the
first place where we would look for one.

Could the shape of the hexagon alone forbid a perfect partition? It is
convex, and its perimeter $6n$ is the smallest of a polyiamond of its
area~\cite{harary1976extremal}; these two properties do not forbid one: the
trapezoid $(0,2,1,2,0,3)$, convex and of the
smallest perimeter 8 for area 8, is the union of the triangle
$(0,2,0,2,0,2)$ and the parallelogram $(0,1,2,0,1,2)$, of area 4 each.

\begin{question}[bounded defect]\label{q:bounded}
Is $\Stri(n)$ bounded by a universal constant?
\end{question}

If $\Stri(n)$ is bounded, its witnesses have at least four pieces for all $n$
outside a set of density zero (Corollaries~\ref{prop:twopiece}
and~\ref{cor:divergence}). The values of
Observation~\ref{prop:upper} are at most 5 for every $n \le 12$, which may
suggest that $\Stri(n)$ is bounded. Several caveats apply:
\begin{enumerate}
\item \emph{Many shapes of each area are not an argument.} There are many
   shapes of large area, but we prove no lower bound on $c(k)$ that grows
   with $k$ (the bound $\sqrt{k}/3$ is stated without proof
   in~\cite{oeisA096004}), and a count shows only that enough shapes exist,
   not that they can be packed.
\item \emph{The square case.} For the square the analogue of condition (N2)
   of Section~\ref{sec:perfect}, with rectangles, holds
   for many $n$, though not for prime $n$. The known values of $M(n)$ rise from
   $M(3) = 2$ to 16, the known value at $n = 68$ and at seven larger
   $n$~\cite{oeisA276523}, and yet
   $M(n) \le 280$ for infinitely many $n$~\cite{okuhnslaughter2026bounded}: there
   too, small $n$ do not show whether the defect stays bounded.
\item \emph{The data is limited.} For $13 \le n \le 100$ the upper bounds at
   hand are the three-piece values of Section~\ref{sec:d3}, and bounds from
   few pieces can be far from $\Stri(n)$: for $n = 9$ the minimum defect with
   at most five pieces is 13, while $\Stri(9) = 5$ is attained with eight
   pieces.
\end{enumerate}

We do not conjecture an answer to Question~\ref{q:bounded}. The best upper bound we prove for every $n \ge 4$ is
$\Stri(n) \le D_3(n) < 4\sqrt3\,n$ (Proposition~\ref{prop:parallel}), with
$\Stri(n) \le 2$ for infinitely many $n$ (Corollary~\ref{cor:defect2r4}); for the square, $M(n) \le 280$ for infinitely
many $n$~\cite{okuhnslaughter2026bounded}. Our bound for every $n$ is linear,
which leaves open a weaker question.

\begin{question}[a sublinear bound]\label{q:sublinear}
Is $\Stri(n) = o(n)$?
\end{question}

For the square, the answer is yes: $M(n) \le 10\,n^{5/6}$ for all large
$n$~\cite{garrison2026mondrian}, which for large $n$ is stronger than the bound
$M(n) \le \ceil{n/\log n} + 3$ proposed by Pegg after checking it for
$n \le 96$~\cite{oeisA276523}. On the square it was also conjectured that $M(n)$
grows with $n$, which the bound 280 above refutes, and it is conjectured that
$M(n) \ne 0$ for every $n$~\cite{okuhnslaughter2026bounded}, the analogue of a
negative answer to Question~\ref{conj:S1}.

We also list further open problems:
\begin{enumerate}
\item \emph{Prove Conjecture~\ref{conj:exact}}, the exact formula for $D_3(n)$.
\item \emph{Four pieces.} Proposition~\ref{thm:fourforms} is a first step toward
   $D_4(n)$, as Theorem~\ref{thm:structure} was for $D_3(n)$; the proof of
   Theorem~\ref{thm:four} meets $\sqrt6$ and $\sqrt{10}$ where three pieces met
   $\sqrt3$, and Corollary~\ref{cor:defect2r4} gives the least defect with
   four pieces on one Pell family. Do four pieces reach defect 2 only on this
   family, and defect 1 never? Is there an analogue of
   Corollary~\ref{cor:d3lower} for four pieces?
\end{enumerate}

\emph{A formal proof.} The arithmetic of this paper is easy for a proof
assistant: the identities behind Corollary~\ref{cor:defect2r4} (that $m$ is
even, the four areas, the step that excludes defect 1) are checked in Lean~4
in the companion repository~\cite{taeuberarpcode}, in a file of some seventy
lines. The geometry is another matter. Theorems~\ref{thm:structure},
\ref{thm:defect3} and~\ref{thm:four} need the lattice, the convex
polyiamonds, the partitions, their networks and the angle count to be
defined first, and none of this is in a library yet. We believe that all of
it can be formalized, and that what stands in the way is neither the
mathematics nor patience but the price of tokens, which a single author
meets sooner than a hexagon meets its perfect partition. So we leave it as
an invitation, addressed in particular to those who own the machines,
Anthropic, Google DeepMind, OpenAI and DeepSeek: take this paper, formalize
it, and, while the meter is running, settle Question~\ref{conj:S1}.

\section*{AI usage statement}

The author chose the problem, named it, set its definitions and decided
which results to pursue and how to state them. The work was done in
collaboration with AI assistants, among them Claude Opus~5.5 and Claude
Fable~5.2 (Anthropic) and Gemini~4 Carbon (Google), directed by the author
throughout. The assistants checked all the results for mathematical
accuracy, caught gaps in the proofs, and helped to improve the algorithms
and some of the proofs. Two results were first found by an assistant, in a
last reading of the manuscript by Claude Fable~5.2: the closed form of
Lemma~\ref{lem:bestcut}, with Proposition~\ref{prop:families}, and the
infinite family of Corollary~\ref{cor:defect2r4}. No assistant is an author.
The author has checked every proof by hand and is responsible for every statement
of the paper; every computed statement is labeled as computed, and its
programs are in the companion repository~\cite{taeuberarpcode}.

\appendix

\raggedbottom
\section{Computational Details}\label{app:comp}

The programs, written in Python and C, and the logs of the computations are
in the companion repository of this paper~\cite{taeuberarpcode}, whose README
names for each statement the program that checks it and says how to rerun it
against the recorded outputs. Table~\ref{tab:checks}, at the end of this appendix, lists the
computer tests of proved statements.

Our enumeration of $c(k)$, by all valid quadruples $(s, t, a, d)$ and their
canonical forms under $D_6$, agrees with the b-file of
A096004~\cite{oeisA096004} for every $k \le 2000$ (\texttt{ck\_bfile\_check.py});
the values of $c(k)$ quoted in Sections~\ref{sec:perfect} and~\ref{sec:open} are among these.

The values of Observation~\ref{prop:d3values} come from
\texttt{d3\_fast.py}, which runs over the configurations of
Theorem~\ref{thm:structure}: after a precomputation of cumulative cell counts
each configuration costs $O(1)$, and congruence, tested on canonical cell
sets, is checked only between pieces of equal area; the run recorded in the
companion repository computes $D_3(n)$ for $2 \le n \le 300$ and $n = 306, 571$,
in 0.34 seconds at $n = 100$ and 17 seconds at $n = 571$. A second program over
the same configurations, \texttt{r3\_exact\_structure.py}, which counts the
cells of each piece directly, gives the same values for $3 \le n \le 20$, and
for $n \le 6$ the census \texttt{three\_pieces.py}, which assumes nothing about
the forms, gives the same values and $D_3(1) = 2$. A third,
\texttt{d3\_polygons.py}, which builds every piece of a two-chord partition as an
exact polygon (and those of the Y-partitions for $n \le 100$; above, it uses the
formulas of Proposition~\ref{prop:closed}) and shares no code with the other programs, gives the same value at every computed $n$ and
lists the optimal partitions by kind; and \texttt{d3\_conjecture\_test.py}
evaluates the formula of Conjecture~\ref{conj:exact} at every computed $n$,
for $2 \le n \le 300$ and $n = 306, 571$, and checks the other statements after
Observation~\ref{prop:d3values}: the bound $2\floor{n\sqrt3} + 1$ with its cases
of equality, and the largest ratio $D_3(n)/n$.

The partitions of Figure~\ref{fig:fourforms} come from \texttt{four\_pieces.py},
which lists all partitions of $\hex(n)$ into four convex polyiamonds and sorts
them by the forms of Proposition~\ref{thm:fourforms}: among the partitions of
$\hex(4)$ into four pairwise non-congruent pieces, the least defects of the
four forms are 8, 27, 19 and 16.

The searches of Observations~\ref{prop:noperfect20} and~\ref{prop:upper} use two implementations; in
Observation~\ref{prop:noperfect20} the second runs for $n \le 23$ and a third runs for $14 \le n \le 38$. The first
implementation generates the pieces as intersections of six lattice
half-planes and, in each window, branches on the first uncovered cell; it
uses integers only. The second generates the pieces as closed lattice
walks, finds the unit triangles of each piece by a floating-point test on
their centroids, checks that their number is the exact area of the piece
and, in each window, branches on the cell with the fewest candidate
pieces, as Knuth's dancing-links implementation of Algorithm X does~\cite{knuth2000dancing}. The two share no code for generating the pieces, for the area
check or for the search.

For Observation~\ref{prop:noperfect20} the searches for $n \le 13$ are the
full ones, with pieces of every area, which rule out defect 0 before any
larger defect (for $n \le 5$ the second implementation starts at defect 1,
which rules out 0 as well); for $n \ge 14$ both keep only the pieces whose
area divides $6n^2$, and for $n \ge 30$ the first one runs as a single C
program that generates the pieces in the same way and branches on the highest uncovered cell. The third
implementation also generates the pieces as intersections of lattice
half-planes, but shares no code with the first.

For Observation~\ref{prop:upper}, for $n \le 6$ each implementation ran on its own,
with its own loop over the windows. For $n \ge 6$ one script drives both: it
loops over the windows, calls the area check and the pieces of each
implementation, writes the placed pieces to a file, starts that
implementation's search and reads its answer. So $n = 6$ ran both ways. For
$n \le 7$ we also ran the first one without the windows and without the
area check, as a single search over all partitions of defect at most
$\Stri(n) - 1$. For $n = 3, 4, 5$ we also formulated each window as an
integer program, solved with a floating-point solver. All these
computations agree. Each partition of Table~\ref{tab:values} is stored
as a list of unit triangles. Both implementations verify that it covers
every triangle of $\hex(n)$ exactly once, that every piece is convex, and
that no two pieces are congruent. The counts of all optimal partitions for
$n \le 7$ and the least defects with at most five pieces for $6 \le n \le 10$
(Section~\ref{sec:upper}) were also computed by both implementations; for the
counts at $n = 6$ and $7$ the second one used a separate search program, which
branches on the highest uncovered cell. Table~\ref{tab:search} gives the size of the search for
each $n$.

\begin{table}[htbp]
\caption{The exhaustive search behind Table~\ref{tab:values}. Classes:
the congruence classes of convex polyiamonds that fit in $\hex(n)$.
Placements: the ways to place them in $\hex(n)$. In both counts
$\hex(n)$ itself is left out. The last two columns give the largest
defect that has to be ruled out, $\Stri(n) - 1$, and how many of the
$6n^2 - 1$ windows the area check leaves to be searched. None of these
windows contains an exact cover.}
\label{tab:search}
\centering
\begin{tabular}{@{}rrrrr@{}}
\toprule
$n$ & Classes & Placements & Defect ruled out & Windows searched \\
\midrule
1 & 3 & 18 & 1 & 0 \\
2 & 21 & 327 & 3 & 7 \\
3 & 64 & 2067 & 2 & 6 \\
4 & 149 & 8249 & 3 & 18 \\
5 & 294 & 25\,150 & 2 & 11 \\
6 & 524 & 64\,109 & 3 & 23 \\
7 & 864 & 143\,721 & 3 & 26 \\
8 & 1347 & 292\,431 & 3 & 31 \\
9 & 2005 & 551\,526 & 4 & 44 \\
10 & 2879 & 978\,527 & 3 & 39 \\
11 & 4008 & 1\,650\,979 & 2 & 18 \\
12 & 5441 & 2\,670\,641 & 1 & 16 \\
\bottomrule
\end{tabular}
\end{table}

The computing time depends on the defect that has to be ruled out more
than on $n$. On an Apple M5 Pro, the first implementation rules out the
smaller defects in less than a minute for each $n \le 8$ and for
$n = 11$ and $n = 12$, and in eight minutes for $n = 10$; each time is the
sum of the running times of the searches of all the windows, each on one
core. For $n = 9$, where defect 4 has to be ruled out in 44 windows, each
window was split into 64 parts on eight cores, and the search took 17
minutes. The second
implementation is slower, mainly because it places each piece by trying
every position: for $n = 12$ this step alone takes about an hour on six
cores.

Table~\ref{tab:shapes} gives the side tuples of the pieces of the optimal
partitions of $\hex(3)$, $\hex(4)$ and $\hex(5)$, so that their
non-congruence can be checked by hand.

\begin{table}[tbp]
\caption{The pieces of the optimal partitions of $\hex(3)$, $\hex(4)$
and $\hex(5)$ of Figure~\ref{fig:optimal16}, by side tuple
$(a, b, c, d, e, f)$ (Section~\ref{sec:count}), type and area. Pieces
of equal area are not congruent: no cyclic shift of one side tuple or of
its reversal gives the other. Left: $n = 3$ and $n = 5$; right: $n = 4$.}
\label{tab:shapes}
\centering\setlength{\tabcolsep}{3pt}
\begin{tabular}[t]{@{}cllr@{}}
\toprule
$n$ & Side tuple & Type & Area \\
\midrule
3 & $(0,1,3,0,1,3)$ & Parallelogram & 6 \\
 & $(0,1,3,1,0,4)$ & Trapezoid & 7 \\
 & $(0,2,1,1,1,2)$ & Pentagon & 7 \\
 & $(0,1,4,0,1,4)$ & Parallelogram & 8 \\
 & $(0,2,1,2,0,3)$ & Trapezoid & 8 \\
 & $(0,1,4,1,0,5)$ & Trapezoid & 9 \\
 & $(0,3,0,3,0,3)$ & Triangle & 9 \\
\midrule
5 & $(0,6,0,6,0,6)$ & Triangle & 36 \\
 & $(1,2,5,2,1,6)$ & Hexagon & 37 \\
 & $(0,3,5,2,1,7)$ & Pentagon & 38 \\
 & $(0,3,5,3,0,8)$ & Trapezoid & 39 \\
\bottomrule
\end{tabular}\quad
\begin{tabular}[t]{@{}cllr@{}}
\toprule
$n$ & Side tuple & Type & Area \\
\midrule
4 & $(0,1,4,0,1,4)$ & Parallelogram & 8 \\
 & $(0,2,1,2,0,3)$ & Trapezoid & 8 \\
 & $(0,2,2,0,2,2)$ & Parallelogram & 8 \\
 & $(0,1,4,1,0,5)$ & Trapezoid & 9 \\
 & $(0,3,0,3,0,3)$ & Triangle & 9 \\
 & $(0,1,5,0,1,5)$ & Parallelogram & 10 \\
 & $(1,1,2,1,1,2)$ & Hexagon & 10 \\
 & $(0,1,5,1,0,6)$ & Trapezoid & 11 \\
 & $(0,2,2,1,1,3)$ & Pentagon & 11 \\
 & $(0,2,2,2,0,4)$ & Trapezoid & 12 \\
\bottomrule
\end{tabular}
\end{table}

\begin{table}[tp]
\caption{Proved statements also tested by computer: what was computed, for
which $n$ or which areas $k$, and by which program. The proofs do not use these computations.}
\label{tab:checks}
\centering
\setlength{\aboverulesep}{0.2ex}\setlength{\belowrulesep}{0.4ex}
\begin{tabular}{@{}>{\raggedright\arraybackslash}p{0.21\textwidth}>{\raggedright\arraybackslash}p{0.75\textwidth}@{}}
\toprule
Statement & Computation \\
\midrule
Lemma~\ref{lem:twopiece}, Corollary~\ref{prop:twopiece} &
  All partitions into two pieces for $2 \le n \le 8$: exactly $3(2n-1)$,
  all chord cuts, $D_2(n) = 8n - 2$ (\texttt{cover\_census.py}). \\
Proposition~\ref{prop:ck} &
  The classes of areas 1 to 5, and the pairs of the proof for every
  $k \le 200\,000$ (\texttt{ck\_pairs\_check.py}). \\
Theorem~\ref{thm:structure}, Proposition~\ref{prop:noperfect3} &
  All partitions into three pieces for $n \le 6$: only the two forms, no
  perfect partition (\texttt{three\_pieces.py}); the same counts for
  $2 \le n \le 5$ by \texttt{cover\_census.py}, with no shared code. \\
Propositions~\ref{prop:closed}, \ref{prop:distance} and~\ref{prop:ybound}; Lemma~\ref{prop:mirror} &
  For $2 \le n \le 8$, every interior apex and both classes
  (\texttt{y\_case\_validation.py}): the formulas against all triangle
  centroids; $D(y) \ge 3d(2n-d)$; the minima $6n - 3$ and, off the mirrors,
  $12n - 5$, with their equality sets; no off-mirror apex at $n = 2$. \\
Theorem~\ref{thm:defect3}, Propositions~\ref{prop:parallel}, \ref{thm:pellfamily} and~\ref{cor:twocuts} &
  $D_3(n) \ge 3$ at every $n \ge 2$ of Observation~\ref{prop:d3values}
  (\texttt{d3\_fast.py}, \texttt{d3\_polygons.py}), equal to 3 only at $n = 11, 153$, as among all
  two-chord partitions into pairwise non-congruent pieces for
  $2 \le n \le 300$ (\texttt{two\_chord\_checks.py}); the partitions of
  Proposition~\ref{thm:pellfamily} as cells for $n \le 48$
  (\texttt{two\_cuts\_cells.py}) and as polygons for $n \le 2000$
  (\texttt{two\_cuts\_polygons.py}, no shared code); for $2 \le n \le 300$,
  Corollary~\ref{cor:d3lower} is attained exactly when $\delta_{\min}(n)$ is
  attained at an $x$ with $4 \mid x - n$, in the values of
  \texttt{d3\_fast.py} (\texttt{two\_cuts\_polygons.py}) and among all
  two-chord partitions with congruence ignored (\texttt{converse\_cuts.py}); the
  partition of Proposition~\ref{prop:parallel} as polygons for
  $4 \le n \le 20\,000$ (\texttt{two\_chord\_checks.py}). \\
Lemma~\ref{lem:anglecount}, Proposition~\ref{thm:fourforms} &
  For $2 \le n \le 8$, an enumeration of all partitions into four convex
  polyiamonds (\texttt{four\_pieces\_census.py}) finds only the four forms and
  verifies the angle count on each; for $2 \le n \le 6$,
  \texttt{four\_pieces.py} and \texttt{four\_pieces\_junctions.py}, with no
  code in common with it (the same pieces), agree on the forms (the second sorts the partitions without a chord by their junction angles). \\
Lemmas~\ref{lem:equalwedges}, \ref{lem:twoY}
  and~\ref{lem:halfhex} &
  Areas by direct cell counts, congruence by canonical forms
  (\texttt{four\_piece\_lemmas.py}): every interior apex in both classes for
  $2 \le n \le 16$, every pair of Y-junctions joined in direction $0^\circ$,
  as in the proof, for $2 \le n \le 10$, and every lattice line through $H^+$
  for $2 \le n \le 16$. \\
Theorem~\ref{thm:four} &
  For even $n \le 8$ (\texttt{four\_pieces\_census.py}), four pieces of equal
  area occur only at $n = 4$ (twelve
  partitions, form (i)) and $n = 8$ (twelve of form (i), twelve of form (iii)),
  each with two congruent pieces; the searches of
  Observation~\ref{prop:noperfect20} find no perfect partition into four
  pieces for even $4 \le n \le 38$ ($\hex(2)$ has no four shapes of area 6). \\
\bottomrule
\end{tabular}
\end{table}

\FloatBarrier
\bibliographystyle{abbrvnat}
\bibliography{refs}

\end{document}